\documentclass[a4paper,reqno]{amsart}
\usepackage[T1]{fontenc}
\usepackage{lmodern}
\usepackage{amsmath,amsthm,mathtools}
\usepackage{MnSymbol}

\usepackage{array}
\usepackage[expansion=false]{microtype}
\usepackage{xcolor}
\usepackage[colorlinks=true,linkcolor=blue!50!black,urlcolor=blue!50!black,citecolor=blue!50!black]{hyperref}

\newtheorem{theorem}{Theorem}[section]
\newtheorem*{theorem*}{Theorem}
\newtheorem{claim}[theorem]{Claim}
\newtheorem{proposition}[theorem]{Proposition}
\newtheorem{lemma}[theorem]{Lemma}
\newtheorem{corollary}[theorem]{Corollary}
\newtheorem*{proposition*}{Proposition}
\newtheorem*{corollary*}{Corollary}
\theoremstyle{definition}
\newtheorem{remark}[theorem]{Remark}

\newtheorem{construction}[theorem]{Construction}
\newtheorem{definition}[theorem]{Definition}
\newtheorem*{definition*}{Definition}
\newtheorem{notation}[theorem]{Notation}

\newtheorem*{convention*}{Convention}

\newtheorem*{question*}{Question}

\let\oldtocsection=\tocsection
\let\oldtocsubsection=\tocsubsection
\renewcommand{\tocsection}[2]{\hspace{0mm}\oldtocsection{#1}{#2}}
\renewcommand{\tocsubsection}[2]{\hspace{6mm}\oldtocsubsection{#1}{#2}}

\usepackage{tikz-cd}
\tikzcdset{arrow style=math font}
\usetikzlibrary{arrows.meta}
\newcommand{\cSet}{\mathsf{cSet}}
\newcommand{\Gra}{\mathsf{Gra}}
\newcommand{\Z}{\mathbb Z}
\newcommand{\R}{\mathbb R}
\newcommand{\colim}{\operatorname*{colim}}
\newcommand{\ad}{\operatorname{ad}}

\newcommand{\base}{\ast}
\hypersetup{pdftitle={The discrete homotopy hypothesis fails for undirected graphs},
pdfauthor={Sergei O. Ivanov and Xiaomeng Xu}}

\title[The discrete homotopy hypothesis fails for undirected graphs]
{The discrete homotopy hypothesis\\ fails for undirected graphs}

\author{Sergei O. Ivanov}
\email{ivanov.s.o.1986@gmail.com}

\author{Xiaomeng Xu}
\address{Mathematical Sciences, University of Southampton, Southampton SO17 1BJ, United Kingdom}
\email{xiaomeng.x.xu@gmail.com, \ Xiaomeng.Xu@soton.ac.uk}

\begin{document}

\begin{abstract}\looseness=-1
The discrete homotopy hypothesis asserts that the cubical nerve
functor $N:\mathsf{Gra}_\infty\to\mathsf{Spc}$ is an equivalence
of $\infty$-categories, where $\mathsf{Gra}_\infty$ is the
$\infty$-categorical localization of the category of undirected
graphs at cubical weak equivalences and $\mathsf{Spc}$ is the
$\infty$-category of spaces. We construct a sequence of finite CW
complexes $X_i$ and essential maps $\alpha_i:X_i\to S^2\vee S^2$
such that, for every graph $G$ and every map $f:S^2\vee S^2\to NG$,
the composite $f\circ\alpha_i$ is nullhomotopic for all sufficiently
large $i$. In particular, $S^2\vee S^2$ does not lie in the
essential image of $N$, disproving the discrete homotopy hypothesis.
As applications, we disprove the suspension conjecture for
discrete cubical homology and Staecker's conjecture on digital
cubical singular homology. We also exhibit an interior cover
of a finite \v{C}ech closure space for which cubical excision
fails and construct a span of finite graphs that has no
pushout in $\mathsf{Gra}_\infty$.
\end{abstract}

\maketitle
\tableofcontents

\section*{Introduction}

Discrete homotopy theory, also known as \emph{$A$-homotopy theory},
grew out of Atkin's work in the 1970s on the connectivity of
simplicial complexes~\cite{Atk72}. Given a simplicial complex and an
integer $q\ge0$, Atkin studied the connectivity of its simplices
by chains of simplices in which consecutive simplices share
a face of dimension at least $q$. This notion of connectivity
can be naturally expressed in terms of an auxiliary graph
whose vertices are the simplices of dimension at least $q$
and whose edges encode this adjacency relation.

Motivated by Atkin's work, Barcelo, Kramer, Laubenbacher
and Weaver \cite{BKLW01} developed a combinatorial homotopy
theory of simplicial complexes and a related homotopy theory
of graphs. In particular, they introduced discrete analogues
of the homotopy groups of a topological space and showed
that the discrete fundamental group of a graph is naturally
isomorphic to the fundamental group of the space obtained
by attaching $2$-cells along all its triangles and
quadrilaterals.

To study higher homotopy groups, Babson, Barcelo, de Longueville
and Laubenbacher~\cite[Section~4]{BBdLL06} associated a cubical
set to each graph. Following Carranza and Kapulkin~\cite{CK24},
we use the version of this construction with both connections.
This gives the \emph{cubical nerve functor}
\begin{equation}\label{eq:cubical-nerve}
 N_1\colon\Gra\longrightarrow\cSet,
\end{equation}
where $\Gra$ and $\cSet$ denote the categories of undirected
graphs and cubical sets with both connections, respectively.
For a graph $G$, the set of $n$-cubes of $N_1G$ is
\begin{equation}
 (N_1G)_n=\Gra(I_1^{\otimes n},G),
\end{equation}
where $I_1^{\otimes n}$ is the graph of the $n$-dimensional cube.
Assuming a cubical analogue of the simplicial approximation
theorem, Babson et al.~\cite[Theorem~5.2]{BBdLL06} identified
the discrete homotopy groups of $G$ with the homotopy groups
of the realization of their cubical set. Carranza and
Kapulkin~\cite[Theorem~5.1]{CK24} proved without this assumption
that the discrete homotopy groups of $G$ are naturally isomorphic
to the homotopy groups of the space $NG=|N_1G|$.

This result suggests a more general question. Does the
cubical nerve induce an equivalence between the homotopy
theory of graphs and the homotopy theory of spaces?

To make this question precise, let $W_{\mathrm{cub}}$ be the class
of \emph{cubical weak equivalences} of graphs, also called
\emph{weak $A$-homotopy equivalences}~\cite[Definition~3.7]{KM27}.
We use the following characterization of this class
(see~\cite[Corollary~1.25]{CK26} and~\cite[Proposition~2.5.5]{EIXYZ26}).
A graph map $w$ is a cubical weak equivalence if and only if
$N_1(w)$ is a weak equivalence of cubical sets.

Consider the $\infty$-categorical localization
\begin{equation}
 \Gra_\infty=\Gra[W_{\mathrm{cub}}^{-1}].
\end{equation}
In the language of $\infty$-categories, the \emph{discrete homotopy
hypothesis} (see~\cite{KM27} and
\cite[Conjecture~1.32 and Remark~1.33]{CK26}) asserts that the
cubical nerve induces an equivalence of $\infty$-categories
\begin{equation}\label{eq:nerve}
 N\colon\Gra_\infty\longrightarrow\mathsf{Spc}.
\end{equation}

One approach to the hypothesis is to compare graphs and spaces
one Postnikov stage at a time. Kapulkin and Mavinkurve
established the case of $1$-types by comparing graphs with
groupoids via the fundamental groupoid functor
\cite[Theorem~3.28]{KM27}. Carranza and Kapulkin proved the
corresponding result for every $n\ge0$~\cite[Theorem~4.5]{CK26}.
More precisely, the cubical nerve induces an equivalence after
localizing graphs and spaces at $n$-equivalences, that is, maps
inducing a bijection on connected components and isomorphisms
on homotopy groups through degree $n$ at every basepoint.
In particular, for every space $X$ and every $n\ge0$ there is
a graph $G_n$ such that $NG_n$ and $X$ have the same $n$-type.
If we ask only for the homotopy groups as abstract groups,
a single graph suffices in all degrees. Indeed,
Wille~\cite[Corollary~4.17]{Wil26} showed that any sequence
of groups $M_1,M_2,\ldots$ with $M_j$ abelian for $j\ge2$
can be realized as the homotopy groups of the nerve of a
connected graph.

The full hypothesis holds for directed graphs. In joint work
with Eldridge, Yau and Zhang, the authors proved that the
directed cubical nerve induces an equivalence
\begin{equation}\label{eq:directed-nerve}
 N\colon\mathsf{DGra}_\infty\xrightarrow{\ \simeq\ }\mathsf{Spc},
\end{equation}
where $\mathsf{DGra}_\infty$ is the localization of directed
graphs at cubical weak equivalences~\cite[Theorem~6.3.3]{EIXYZ26}.
An undirected graph can be regarded as a directed graph in which
every arrow occurs together with its reverse. On such graphs
the directed cubical nerve agrees with~\eqref{eq:cubical-nerve}.
Can every homotopy type still be realized under this symmetry
condition?

Our main result gives a negative answer.

\begin{theorem*}[Theorem~\ref{thm:collapse}]
Let $P=M(\Z/3,4)$ be the $5$-dimensional mod-$3$ Moore space.
There is a sequence of essential maps
\begin{equation}
 \alpha_i\colon \Sigma(P^{\wedge 4^i})
 \longrightarrow S^2\vee S^2,\qquad i\ge0,
\end{equation}
such that, for every graph $G$ and every map $f\colon S^2\vee S^2\to NG$,
the composite $f\circ\alpha_i$ is nullhomotopic for all sufficiently
large $i$.
\end{theorem*}

The sequence $(\alpha_i)$ is independent of $G$ and $f$.
The threshold cannot be chosen uniformly, even for finite graphs.
Indeed, for each $i$ we can choose a finite graph $G$ and a map
$f\colon S^2\vee S^2\to NG$ such that $f\circ\alpha_i$ is
essential (see the proof of Proposition~\ref{prop:no-pushout}).

It follows from the theorem that $S^2\vee S^2$ is not a homotopy
retract of $NG$ for any graph $G$ (Corollary~\ref{cor:wedge}).
Thus, although a connected graph nerve can have the same
homotopy groups as $S^2\vee S^2$ in every degree, no single
map from the wedge to a graph nerve can induce isomorphisms
on all these groups. In particular, the functor~\eqref{eq:nerve}
is not essentially surjective, so the discrete homotopy
hypothesis is false.

\medskip
\noindent\textbf{Applications.}
In Section~\ref{sec:applications} we answer several questions
in discrete homotopy theory and digital topology, including four
from the problem list of the 2023 workshop at the American
Institute of Mathematics~\cite{AIM23}.

The first five applications use the same seven-vertex graph
$\Theta$, formed by three internally disjoint paths of lengths
$2,3,3$ with common endpoints.

\begin{figure}[!htbp]
\centering
\begin{tikzpicture}[x=1cm,y=1cm,line width=.6pt]
 \coordinate (L) at (-1.65,0);
 \coordinate (R) at (1.65,0);
 \draw (L) -- (0,0) -- (R);
 \foreach \y in {-.86,.86}{
   \draw (L) -- (-.77,\y) -- (.77,\y) -- (R);
   \fill (-.77,\y) circle[radius=2pt] (.77,\y) circle[radius=2pt];
 }
 \fill (L) circle[radius=2pt] (0,0) circle[radius=2pt] (R) circle[radius=2pt];
\end{tikzpicture}
\caption{The seven-vertex graph $\Theta$.}
\label{fig:theta}
\end{figure}
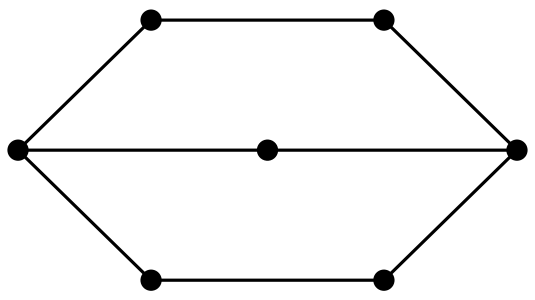

\noindent
The discrete cubical homology of $\Theta$ is that of a wedge of
two circles. For
$n\ge3$, let $\Sigma_n\Theta$ be the graph obtained from
$\Theta\otimes I_n$ by collapsing the two end copies of $\Theta$
to two distinct vertices. We show that $N\Sigma_n\Theta$ has
the integral homology of $S^2\vee S^2$ through degree $n$,
but that
\begin{equation}
 H_q(N\Sigma_n\Theta;\Z)\ne0
 \qquad\text{for some }q>n.
\end{equation}
This disproves the suspension conjecture of Ebel, Kapulkin and
Kershaw~\cite[Conjecture~4.3]{EKK26} for every length $n\ge3$.

The first degree above two with nonzero homology tends to
infinity with $n$. Thus $\Sigma_n\Theta$ and $\Sigma_{n+1}\Theta$
have different cubical homology for infinitely many $n$,
answering the question following~\cite[Conjecture~2.1]{AIM23}.

Carranza and Kapulkin~\cite[Conjecture~2.1]{AIM23}
conjectured that graphs admit all small homotopy colimits with
respect to cubical weak equivalences. We show that even the span
\begin{equation}
 \base\longleftarrow\Theta\longrightarrow\base
\end{equation}
has no pushout in $\Gra_\infty$. Here we use the full statement
of Theorem~\ref{thm:collapse}. A pushout would give a single
map from $S^2\vee S^2$ to a graph nerve through which the
comparison maps to all $N\Sigma_n\Theta$ would factor. For
each fixed $i$, these comparison maps preserve the essentiality
of $\alpha_i$ once $n$ is sufficiently large.

None of the graphs $\Sigma_n\Theta$ contains an injective
$3$-cube. Thus restricting to injective cubes, as suggested by
Jamil~\cite[Problem~2.3]{AIM23}, can miss nonzero homology
in arbitrarily high degrees.

Deleting one pole at a time from $\Sigma_n\Theta$ gives an
interior cover of the associated \v{C}ech closure space by two
contractible subgraphs. Excision fails for this cover in cubical
homology with the inductive product and the two-point
indiscrete interval. This answers a question of Mili\'cevi\'c~\cite[Problem~4.2]{AIM23}
in this setting (see also~\cite[Remark~5.8]{BM21}).

Our final application concerns digital topology. On a subset of
the integer lattice, join points at Euclidean distance one.
One can compute homology using all singular cubes in this graph
or using just the elementary lattice cubes. Staecker~\cite[Conjecture~6.3]{Sta21} conjectured
that the two theories give isomorphic homology groups.
Our counterexample consists of the $51$ lattice points on the
boundaries of $[0,2]^3$ and $[-2,0]^3$. It also disproves the comparison
conjecture of Jamil, Staecker and Ali~\cite[Conjecture~6.9]{JSA22}
and answers a question of Jamil and Behrens~\cite[Question~6.3]{JB26}.

\begin{convention*}
For a cubical set $X$, we write $|X|$ for its geometric realization
as a space and $|X|_k$ for its realization as a graph at scale $k$
(Construction~\ref{con:graphic_real_nerve_adjunction}). We write
$\base$ for a basepoint of a graph or a space. Suspensions, smash
products and loop spaces are based. A map is \emph{essential}
if it is not nullhomotopic, even as an unbased map.
\end{convention*}

\numberwithin{equation}{section}
\section{Homotopy retracts of graph nerves}\label{sec:finite}

We use the realization--nerve adjunctions of Carranza and
Kapulkin~\cite{CK24} to factor maps from finite cubical sets to
graph nerves. This gives a criterion for the realization of a
finite cubical set to be a homotopy retract of a graph nerve.

Graphs are undirected and reflexive. We write $x\leftrightarrow y$
for an edge, so $x\leftrightarrow x$ for every vertex $x$.
Graph maps preserve edges.
The box product $G\otimes H$ has vertex set $V(G)\times V(H)$, and it has an edge $(x,y)\leftrightarrow (x',y')$ if either $x\leftrightarrow x'$ and $y=y'$ or $y\leftrightarrow y'$ and $x=x'$. Write $I_k$ for the path graph
\begin{equation}
    0\leftrightarrow 1 \leftrightarrow\cdots\leftrightarrow k.
\end{equation}
For graph maps $f,g\colon G\to H$, we write $f\leftrightarrow g$
if $f(x)\leftrightarrow g(x)$ for every vertex $x$ of $G$.
A \emph{graph homotopy} from $f$ to $g$ is a finite sequence of graph
maps $f=f_0\leftrightarrow f_1\leftrightarrow\cdots\leftrightarrow f_L=g$
or, equivalently, a graph map $G\otimes I_L\to H$ restricting to $f$
and $g$ at the endpoints. We write $f\sim g$ if such a graph homotopy
exists. Thus $\sim$ is the equivalence relation generated by
$\leftrightarrow$ on $\Gra(G,H)$.
A graph is \emph{contractible} if its identity map is graph homotopic
to a constant map.
\begin{construction}\label{con:graphic_real_nerve_adjunction}
    For $k\ge1$, there is a cocubical graph $\Box\to \Gra$ defined by sending $[1]^n$ to $I_k^{\otimes n}$. The coface maps, codegeneracy maps and coconnections are induced by inserting endpoints, deleting coordinates and taking the minimum or maximum of two consecutive coordinates respectively. By the standard argument of left Kan extensions, we obtain an adjunction $|-|_k\dashv N_k$ between $\cSet$ and $\Gra$ given by
    \begin{equation}\label{eq:adjunction}
         |X|_k=\colim_{\Box^n\to X}I_k^{\otimes n},\qquad
         (N_kG)_n=\Gra(I_k^{\otimes n},G).
    \end{equation}
     We denote the unit by
     \begin{equation}\label{eq:unit}
         \eta_X^k\colon X\longrightarrow N_k(|X|_k).
    \end{equation}
\end{construction}

By Carranza and Kapulkin~\cite[Proposition~3.5 and Theorem~4.5]{CK24},
the cubical set
\begin{equation}\label{eq:union}
 N_\infty G=\colim_{k\ge1}N_kG
\end{equation}
is a Kan complex. To pass from $N_kG$ to $N_{k+1}G$, precompose
in each coordinate with $I_{k+1}\to I_k$, collapsing the first
edge for odd $k$ and the last for even $k$.
Each transition map is anodyne by~\cite[Proposition~2.4.4]{EIXYZ26},
applied to $G$ regarded as a digraph with symmetric arrows.
Consequently, for every $k\ge1$ the canonical inclusion
$i_k\colon N_kG\hookrightarrow N_\infty G$ is a weak equivalence
(see also~\cite[Corollary~4.13]{CK24} and~\cite[Remark~2.4.6]{EIXYZ26}).
In particular, $|i_1|$ identifies $NG=|N_1G|$ with $|N_\infty G|$
in the homotopy category of spaces.

A cubical set is \emph{finite} if it has finitely many nondegenerate
cubes, counting images of degeneracies and connections as degenerate.
Every cubical set is cofibrant and the fibrant objects are the Kan
complexes~\cite[Theorem~1.10]{CK26}. Geometric realization is a left
Quillen equivalence~\cite[Theorem~2.1.7]{EIXYZ26} and hence induces
an equivalence between the homotopy categories of cubical sets and spaces.

\begin{proposition}[Factorization through the unit]\label{prop:unit-factorization}
Let $X$ be a finite cubical set, $G$ a graph and
$f\colon X\to N_\infty G$ a morphism in the homotopy category
of cubical sets. Then for every sufficiently large $k$ there is
a graph map $g_k\colon |X|_k\to G$ such that the diagram
\begin{equation}\label{eq:unit-factorization}
 \begin{tikzcd}[column sep=large, row sep=large]
  X \arrow[r,"f"] \arrow[d,"\eta_X^k"'] & N_\infty G \\
  N_k(|X|_k) \arrow[r,"N_k(g_k)"'] & N_kG \arrow[u,"i_k"']
 \end{tikzcd}
\end{equation}
commutes in the homotopy category.
\end{proposition}

\begin{proof}
Since $X$ is cofibrant and $N_\infty G$ is Kan, we can represent $f$
by a cubical map $X\to N_\infty G$. By \eqref{eq:union}, the images
of the finitely many nondegenerate cubes of $X$ lie in a common
stage $N_{k_0}G$. These cubes generate $X$, so the chosen map factors
through the cubical subset $N_kG$ for every $k\ge k_0$. Taking $g_k$
to be the adjoint of the resulting map $X\to N_kG$ makes
diagram~\eqref{eq:unit-factorization} commute.
\end{proof}

\begin{proposition}\label{prop:unit}
For a finite cubical set $X$, the following are equivalent.
\renewcommand{\theenumi}{\roman{enumi}}
\begin{enumerate}
\item\label{cond:graph-retract}
$|X|$ is a homotopy retract of $NG$ for some graph $G$.
\item\label{cond:one-unit}
For some integer $k\ge1$, the unit $\eta_X^k$ admits a left inverse
in the homotopy category of cubical sets.
\item\label{cond:large-units}
For all sufficiently large $k$, the unit $\eta_X^k$ admits a left
inverse in the homotopy category of cubical sets.
\end{enumerate}
\end{proposition}

\begin{proof}
\textup{(\ref{cond:graph-retract}) $\Rightarrow$ (\ref{cond:large-units}).}
By~(\ref{cond:graph-retract}) and the equivalence between the
homotopy categories of cubical sets and spaces, there is a morphism
$f\colon X\to N_\infty G$ with a left inverse
$r\colon N_\infty G\to X$ in the homotopy category.
For all sufficiently large $k$,
Proposition~\ref{prop:unit-factorization} gives a left inverse
$r\circ i_k\circ N_k(g_k)$ of $\eta_X^k$.

\smallskip\noindent
\textup{(\ref{cond:large-units}) $\Rightarrow$ (\ref{cond:one-unit}).}
This is immediate.

\smallskip\noindent
\textup{(\ref{cond:one-unit}) $\Rightarrow$ (\ref{cond:graph-retract}).}
Put $G=|X|_k$ and let $s$ be a left inverse of $\eta_X^k$ in
the homotopy category. Since $i_k$ is a weak equivalence,
$s\circ i_k^{-1}$ is a left inverse of
\begin{equation}
 X\xrightarrow{\eta_X^k}N_kG\xrightarrow{i_k}N_\infty G .
\end{equation}
Thus $|X|$ is a homotopy retract of $NG$.
\end{proof}

\section{A cubical criterion for nullhomotopy}\label{sec:criterion}

Throughout this section, $X\subset\R^n$ is a finite cubical complex
of dimension at most two. We give a criterion for a continuous map
into $X$ to become nullhomotopic after composition with the geometric
realization of the unit of $|-|_k\dashv N_k$.

\begin{notation}\label{not:coordinate-model}
For each integer $k\ge1$, consider the standard cubulation of $\R^n$
by cubes of side length $1/k$ with vertices in $\tfrac1k\Z^n$.
For $x\in\R^n$, let $\mathsf{Cube}_k(x)$ denote the smallest closed
cube of this cubulation containing $x$. For every $a\in\tfrac1k\Z^n$,
\begin{equation}\label{eq:grid-vertex}
 a\in\mathsf{Cube}_k(x)\quad\Longleftrightarrow\quad
 \|a-x\|_\infty<\frac1k.
\end{equation}
Indeed, in each coordinate the multiples of $1/k$ at distance
strictly less than $1/k$ from $x_i$ are precisely the endpoints of
the smallest grid interval containing $x_i$, a singleton if
$x_i\in\tfrac1k\Z$.

For any subcomplex
$C\subset\R^n$ of this cubulation, let $G_k(C)$ denote its
$1$-skeleton, regarded as a reflexive graph. Thus
$V(G_k(C))=C\cap\tfrac1k\Z^n$.

Fix a finite cubical complex $X\subset\R^n$ in the standard unit
cubulation and assume that $\dim X\le2$.
Choose a vertex $\base$ of $X$ and equip $X$ with the ambient
$\ell_\infty$-metric. Each of the above cubulations subdivides $X$, and
\begin{equation}
 \mathsf{Cube}_k(x)\subseteq\mathsf{Cube}_1(x)\subseteq X
 \qquad\text{for all }x\in X.
\end{equation}
Ordering the coordinates by their indices and orienting each axis
in the positive direction turns the unit cubulation of $X$ into a
cubical set $X_{\mathrm{cub}}$ with realization $X$.
We identify the graph realization $|X_{\mathrm{cub}}|_k$ with
$G_k(X)$ by subdividing each unit cube of $X$ into cubes of side
length $1/k$. In particular,
\begin{equation}
 V(G_1(X))=X\cap\Z^n\subseteq V(G_k(X))=X\cap\tfrac1k\Z^n.
\end{equation}
All these graphs have the same basepoint $\base$. We omit the
subscript of $X_{\mathrm{cub}}$ when writing the geometric realization
of the unit,
\begin{equation}\label{eq:general-unit}
 |\eta^k|=\bigl|\eta^k_{X_{\mathrm{cub}}}\bigr|
 \colon X\longrightarrow |N_kG_k(X)|.
\end{equation}
\end{notation}

\begin{lemma}[Compatible rounding rules]\label{lem:two-roundings}
For each integer $k\ge1$, there are functions
\begin{equation}
 p_0,p_1\colon X\longrightarrow V(G_k(X)),
\end{equation}
natural with respect to inclusions of finite cubical complexes
of dimension at most two in the standard unit cubulation of $\R^n$,
such that $p_e(x)$ is a vertex of $\mathsf{Cube}_k(x)$ for $e=0,1$
and
\begin{equation}\label{eq:roundings}
 \|x-y\|_\infty<\frac{1}{3k}\quad\Longrightarrow\quad
 p_0(x)\leftrightarrow p_1(y).
\end{equation}
\end{lemma}

\begin{proof}
Color the grid vertices by
\begin{equation}
 \kappa\colon V(G_k(X))\longrightarrow\{0,1\},\qquad
 \kappa(v)\equiv\sum_{j=1}^n kv_j\pmod 2.
\end{equation}
Let $V_e$ be the set of vertices of color $e$, and let $<$ denote
the lexicographic order on $\tfrac1k\Z^n$. For each $x\in X$, order
the vertices of $V_e$ by increasing distance from $x$, breaking ties
by $<$ (Figure~\ref{fig:two-roundings}). In other words,
\begin{equation}
 v\prec_x w\quad\Longleftrightarrow\quad
 \bigl(\|v-x\|_\infty,v\bigr)<_{\mathrm{lex}}\bigl(\|w-x\|_\infty,w\bigr).
\end{equation}
Define
\begin{equation}\label{eq:rounding-formula}
 p_e(x)=
 \begin{cases}
  x,& x\in V(G_k(X)),\\
  \min_{\prec_x} V_e,& x\notin V(G_k(X)).
 \end{cases}
\end{equation}
If $x$ is not a grid vertex, then $\mathsf{Cube}_k(x)$ has positive
dimension and contains vertices of both colors. By~\eqref{eq:grid-vertex},
its vertices are precisely the grid vertices at distance less than
$1/k$ from $x$. Thus each $V_e$ has a unique least element under
$\prec_x$, and it belongs to $\mathsf{Cube}_k(x)$. Since the choice
depends only on this cube and $x$, both rules are natural under
inclusions. Moreover, any two vertices of opposite colors in a cube
of dimension at most two differ in exactly one coordinate, since
they differ in an odd number of coordinates. In particular,
$p_0(x)\leftrightarrow p_1(x)$ for all $x\in X$.

\begin{figure}[htbp]
\centering
\begin{tikzpicture}[x=2.55cm,y=2.55cm,font=\small]
 \draw (0,0) rectangle (2,1);
 \draw[line width=1.4pt] (0,1) -- (1,1) -- (1,0);
 \draw[densely dotted] (.8,.8) -- (1,1) (1.1,.5) -- (1,0);
 \foreach \i/\j in {0/0,1/1,2/0}
   \fill (\i,\j) circle[radius=2.1pt];
 \foreach \i/\j in {0/1,1/0,2/1}
   \filldraw[fill=white,line width=.65pt] (\i,\j) circle[radius=2pt];
 \node[above] at (0,1) {$a$};
 \node[above] at (1,1) {$b$};
 \node[below] at (1,0) {$c$};
 \fill (.8,.8) circle[radius=1.1pt] node[left] {$x$};
 \fill (1.1,.5) circle[radius=1.1pt] node[right] {$y$};
\end{tikzpicture}
\caption{Two squares of side length $1/k$ with the origin at the
lower left. Solid vertices have color zero. For $x=(0.8/k,0.8/k)$
and $y=(1.1/k,0.5/k)$, we have $p_0(x)=p_0(y)=b$. The vertices
$a$ and $c$ are equidistant from $x$, so $a<c$ gives $p_1(x)=a$.
Although $\|x-y\|_\infty=\frac{3}{10k}<\frac{1}{3k}$, the vertices $p_1(x)=a$
and $p_1(y)=c$ are diagonally opposite.}
\label{fig:two-roundings}
\end{figure}
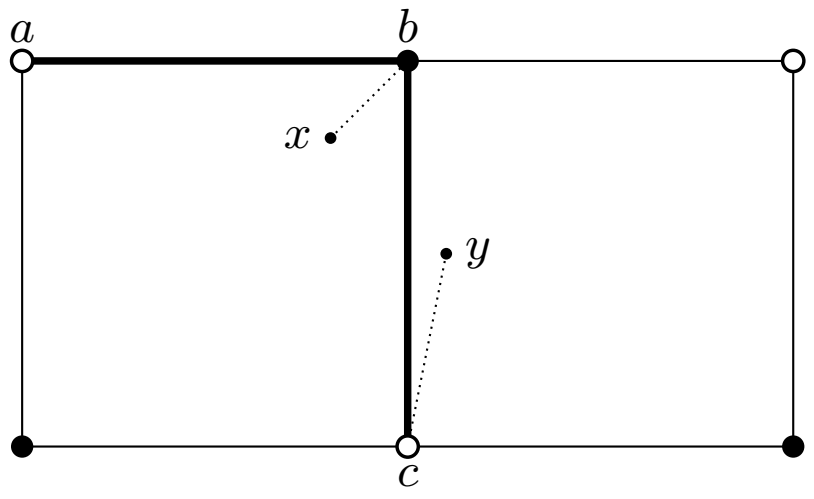

We claim that for every $x\in X$ that is not a grid vertex,
\begin{equation}\label{eq:rounding-distances}
 \|x-p_0(x)\|_\infty+\|x-p_1(x)\|_\infty=\frac1k.
\end{equation}
The left-hand side is at least $1/k$ since the two vertices are
adjacent and distinct. For the reverse inequality, round each
coordinate of $x$ to a nearest multiple of $1/k$ to obtain a vertex
$u$ of $\mathsf{Cube}_k(x)$. Put $r=\|x-u\|_\infty$, so
$0<r\le\frac{1}{2k}$. Choose a coordinate $i$ with $|x_i-u_i|=r$ and
let $v$ be the other endpoint of the edge of $\mathsf{Cube}_k(x)$
through $u$ in direction $i$. Then
\begin{equation}
 \|x-v\|_\infty=|x_i-v_i|=\frac1k-r,
\end{equation}
since the other coordinate differences are at most $r\le 1/k-r$.
As $u$ and $v$ have opposite colors, minimality in
\eqref{eq:rounding-formula} gives the upper bound $r+(1/k-r)=1/k$.

To prove~\eqref{eq:roundings}, put $\delta=\|x-y\|_\infty<\frac{1}{3k}$.
If $x$ is a grid vertex, it is the unique nearest grid vertex to $y$,
so $p_{\kappa(x)}(y)=x$. Thus $p_0(x)=x$ equals or is adjacent to
$p_1(y)$. The case where $y$ is a grid vertex is similar.

Suppose now that neither point is a grid vertex. Since $p_1(x)$
has color one, the choice of $p_1(y)$ gives
\begin{equation}
 \|y-p_1(y)\|_\infty\le\|y-p_1(x)\|_\infty
 \le\delta+\|x-p_1(x)\|_\infty.
\end{equation}
By the triangle inequality and~\eqref{eq:rounding-distances},
\begin{equation}
 \begin{aligned}
 \|y-p_0(x)\|_\infty+\|x-p_1(y)\|_\infty
 &\le \|x-p_0(x)\|_\infty+\|y-p_1(y)\|_\infty+2\delta\\
 &\le \frac1k+3\delta<\frac2k.
 \end{aligned}
\end{equation}
At least one of the two distances on the left is less than $1/k$.
By~\eqref{eq:grid-vertex}, either $p_0(x)\in\mathsf{Cube}_k(y)$
or $p_1(y)\in\mathsf{Cube}_k(x)$. In either case $p_0(x)$ and
$p_1(y)$ are vertices of opposite colors in a common cube, so they
are adjacent.
\end{proof}

\begin{notation}\label{not:family-compactification}
Let $T\subset\R^m$ be a finite cubical complex in the standard unit
cubulation with a chosen vertex $\base$. We identify $S^N$ with the
one-point compactification of $\R^N$. Consider a continuous map
\begin{equation}\label{eq:continuous-family}
 F\colon\R^N\times T\longrightarrow X,\qquad
 (x,\lambda)\longmapsto F(x,\lambda).
\end{equation}
A map vanishes where it takes the value $\base$. Its support is
the closure of the set where it does not vanish.
If $F$ has compact support and vanishes on
$\R^N\times\{\base\}$, it induces a based map
\begin{equation}\label{eq:compactified-family}
 \overline{F}\colon S^N\wedge T\longrightarrow X.
\end{equation}
\end{notation}

\noindent\begin{minipage}{\linewidth}
\begin{theorem}\label{thm:rounding}
Let $X\subset\R^n$ and $T\subset\R^m$ be finite cubical complexes
in the standard unit cubulations of their ambient spaces.
Choose a vertex $\base$ in each and assume that $\dim X\le2$.
Let $k,N\ge1$ be integers and consider a continuous map
\begin{equation}
 F\colon\R^N\times T\longrightarrow X.
\end{equation}
Suppose that $F$ satisfies the following three conditions.
\renewcommand{\theenumi}{\roman{enumi}}
\begin{enumerate}
\item\label{cond:support}
The map $F$ has compact support and satisfies $F(x,\base)=\base$
for every $x\in\R^N$.
\item\label{cond:lattice}
For every $x\in(\Z+\tfrac12)^N$ and $\lambda\in T$, we have
$F(x,\lambda)=\base$.
\item\label{cond:variation}
For all $x\in\R^N$, $\lambda\in T$, $t\in[-1,1]$ and standard basis
vectors $e_j$,
\begin{equation}
 \|F(x+te_j,\lambda)-F(x,\lambda)\|_\infty<\frac{1}{3k}.
\end{equation}
\end{enumerate}
Then the composite
\begin{equation}\label{eq:rounded-composite}
 S^N\wedge T\xrightarrow{\overline F}X\xrightarrow{|\eta^k|}|N_kG_k(X)|
\end{equation}
is based nullhomotopic.
\end{theorem}
\end{minipage}

\begin{remark}[Idea of the proof]
The proof consists of two steps. First, we choose a sufficiently
large box $B\subseteq\R^N$ and approximate the restriction of $F$
to $B\times T$ by a graph map
\begin{equation}
 w_0\colon G_{k\ell}(B\times T)\longrightarrow G_k(X)
\end{equation}
for a sufficiently large $\ell$. In the second step, we work entirely at the level of graph maps.
We construct a sequence of graph maps
\begin{equation}
 w_0\leftrightarrow w_1\leftrightarrow\cdots\leftrightarrow w_N
\end{equation}
by successively rounding the coordinates of $x$ to half-integers.
For each $0\le j\le N$, the map $w_j$ depends only on the
restriction of $F$ to
\begin{equation}
 (\Z+\tfrac12)^j\times\R^{N-j}\times T.
\end{equation}
Condition~(\ref{cond:variation}), together with
Lemma~\ref{lem:two-roundings}, ensures that consecutive graph maps
are pointwise adjacent. Finally, condition~(\ref{cond:lattice})
ensures that $w_N$ is constant, so $w_0\sim\base$.
\end{remark}

\begin{proof}[Proof of Theorem~\ref{thm:rounding}]
By condition~(\ref{cond:support}), $\operatorname{supp}(F)$ is compact.
We can therefore choose an integer $H\geq 1$ such that
\begin{equation}
 \operatorname{supp}(F)\subseteq\operatorname{int}(B)\times T,
 \qquad B=[-H-\tfrac12,H+\tfrac12]^N.
\end{equation}
Since the same condition gives $F(x,\base)=\base$ for all $x$,
$F$ vanishes on $(\partial B\times T)\cup(B\times\{\base\})$.

Since the endpoints of the coordinate intervals of $B$ are
half-integers, $B\times T$ is a subcomplex of the standard cubulation
of $\R^{N+m}$ of side length $1/\ell$ for every positive even
integer $\ell$. By uniform continuity of $F$ on $B\times T$, choose
such an $\ell$ so large that the $\ell_\infty$-diameter of $F(\sigma)$
is less than $\frac{1}{3k}$ for every closed cube $\sigma$ of this
subdivision.

Let $(B\times T)_{\mathrm{cub},\ell}$ be the cubical set of this
subdivision, with the axes in their ambient order. We identify each
closed cube $\sigma$ of the subdivision with the corresponding
nondegenerate cube of $(B\times T)_{\mathrm{cub},\ell}$. In the graph
realization $\bigl|(B\times T)_{\mathrm{cub},\ell}\bigr|_k$, each edge
of length $1/\ell$ is divided into $k$ edges of length $\frac{1}{k\ell}$.
Each closed $q$-cube $\sigma$ thus contributes a grid
$G_{k\ell}(\sigma)\cong I_k^{\otimes q}$. Gluing these grids along
common faces gives the identifications
\begin{equation}\label{eq:subdivision-realizations}
 \bigl|(B\times T)_{\mathrm{cub},\ell}\bigr|\cong B\times T,\qquad
 \bigl|(B\times T)_{\mathrm{cub},\ell}\bigr|_k\cong G_{k\ell}(B\times T).
\end{equation}

For each closed cube $\sigma$ of the subdivision, define the cubical subcomplex
$X_\sigma$ of $X$ by
\begin{equation}\label{eq:vertices-g-sigma}
 X_\sigma=\bigcup_{z\in F(\sigma)}\mathsf{Cube}_1(z),\qquad
 V(G_k(X_\sigma))=V(G_k(X))\cap X_\sigma.
\end{equation}

\begin{samepage}
\begin{claim}\label{clm:contractible}
For each closed cube $\sigma$ of the subdivision, $G_k(X_\sigma)$ is contractible.
\end{claim}

\begin{proof}[Proof of Claim~\ref{clm:contractible}]
The graph $G_k(X_\sigma)$ is the union of the grids
$G_k(\mathsf{Cube}_1(z))$ for $z\in F(\sigma)$.
Fix $z_0\in F(\sigma)$ and round each coordinate of $z_0$ to a
nearest integer to obtain $a\in\Z^n$. For every $z\in F(\sigma)$,
the choice of $\ell$ gives
\begin{equation}
 \|a-z\|_\infty\le\|a-z_0\|_\infty+\|z_0-z\|_\infty
 <\frac12+\frac{1}{3k}<1.
\end{equation}
By \eqref{eq:grid-vertex} with $k=1$, we have
$a\in\mathsf{Cube}_1(z)$ for every $z\in F(\sigma)$.
Thus all the grids share the vertex $a$.

To contract $G_k(X_\sigma)$ to $a$, fix a coordinate.
Move each vertex a distance $1/k$ toward $a$ in that coordinate,
leaving it fixed if the coordinates already agree.
This operation preserves each constituent grid and is a graph map
on each of them. Repeat until all vertices agree with $a$
in that coordinate, then proceed to the next coordinate.
Since each step moves every vertex by at most one edge, this
gives a graph homotopy from the identity to the constant map at $a$.
\end{proof}
\end{samepage}

The graph $G_{k\ell}(B\times T)$ is bipartite after removing the loops,
since it is a subgraph of a cubical lattice. Choose a two-coloring
$\chi$ of its vertices by $0$ and $1$. Every edge of this finer grid
lies in a cube $\sigma$ of the $1/\ell$-subdivision, so the $F$-values
at its endpoints are at distance less than $\frac{1}{3k}$ by the
choice of $\ell$.
Lemma~\ref{lem:two-roundings} therefore gives a graph map
\begin{equation}\label{eq:initial-rounding}
 w_0\colon G_{k\ell}(B\times T)\longrightarrow G_k(X),\qquad
 w_0(v)=p_{\chi(v)}(F(v)).
\end{equation}
By \eqref{eq:subdivision-realizations}, the domain of $w_0$ is
$\bigl|(B\times T)_{\mathrm{cub},\ell}\bigr|_k$. Under the adjunction
$|-|_k\dashv N_k$, the graph map $w_0$ corresponds to a cubical map
\begin{equation}
 \widehat{w}_0\colon (B\times T)_{\mathrm{cub},\ell}\longrightarrow N_kG_k(X).
\end{equation}
Explicitly, $\widehat{w}_0$ sends each closed $q$-cube $\sigma$ to the
restriction of $w_0$ to the entire grid $G_{k\ell}(\sigma)\cong I_k^{\otimes q}$.
These restrictions agree on common faces. Identifying
$\bigl|(B\times T)_{\mathrm{cub},\ell}\bigr|$ with $B\times T$ as in
\eqref{eq:subdivision-realizations}, we obtain the continuous map
\begin{equation}\label{eq:realized-rounding}
 |\widehat{w}_0|\colon B\times T\longrightarrow |N_kG_k(X)|.
\end{equation}

\begin{claim}\label{clm:comparison}
The maps $|\widehat{w}_0|$ and $|\eta^k|\circ F$ from $B\times T$
to $|N_kG_k(X)|$ are homotopic relative to
$(\partial B\times T)\cup(B\times\{\base\})$.
\end{claim}

\begin{proof}[Proof of Claim~\ref{clm:comparison}]
Fix a closed cube $\sigma$ of the subdivision. By
Claim~\ref{clm:contractible}, the graph $G_k(X_\sigma)$ is contractible.
Hence $|N_kG_k(X_\sigma)|$ is contractible by
\cite[Lemma~2.4.1 and its proof]{EIXYZ26}. Indeed, regarding each edge
as a pair of opposite arrows preserves graph homotopies, and the
$J$-nerve of the resulting digraph agrees with $N_k$ for any
orientation $J$ of the path of length $k$.

Both $|\widehat{w}_0|$ and $|\eta^k|\circ F$ carry $\sigma$ into
$|N_kG_k(X_\sigma)|$.
Indeed, since $F(\sigma)\subseteq X_\sigma$, we can apply
Lemma~\ref{lem:two-roundings} to $X_\sigma$ and use
\eqref{eq:initial-rounding} to obtain a graph map
\begin{equation}
 G_{k\ell}(\sigma)\longrightarrow G_k(X_\sigma).
\end{equation}
By naturality of the rounding rules, its composite with
$G_k(X_\sigma)\hookrightarrow G_k(X)$ is the restriction of $w_0$
to $G_{k\ell}(\sigma)$. Thus $\widehat{w}_0(\sigma)$ is a cube of
$N_kG_k(X_\sigma)$, giving $|\widehat{w}_0|(\sigma)\subseteq |N_kG_k(X_\sigma)|$.
For $|\eta^k|\circ F$ the assertion follows by realizing
the naturality square of the unit for the inclusion
$X_\sigma\hookrightarrow X$.

By condition~(\ref{cond:support}), $F$ vanishes on
$(\partial B\times T)\cup(B\times\{\base\})$. Since $|\eta^k|$ and
both rounding rules preserve the basepoint, the two maps agree
there at $\base$. Take the constant homotopy on this subcomplex
and extend it over the remaining cubes in order of
increasing dimension. For each face $\sigma'$ of $\sigma$ we have
$X_{\sigma'}\subseteq X_\sigma$ and hence
$G_k(X_{\sigma'})\subseteq G_k(X_\sigma)$. Thus the map already
defined on the boundary of $\sigma\times[0,1]$ takes values in
$|N_kG_k(X_\sigma)|$.
It extends over the prism because this space is contractible.
\end{proof}

\begin{claim}\label{clm:contraction}
The map $|\widehat{w}_0|$ is nullhomotopic relative to
$(\partial B\times T)\cup(B\times\{\base\})$.
\end{claim}

\begin{proof}[Proof of Claim~\ref{clm:contraction}]
For each $0\le j\le N$, define a map of vertex sets
\begin{equation}
 R_j\colon V\bigl(G_{k\ell}(B\times T)\bigr)
 \longrightarrow V\bigl(G_{k\ell}(B\times T)\bigr)
\end{equation}
by rounding the first $j$ coordinates of $x$ down to half-integers.
Explicitly, for a vertex $(x,\lambda)$ with $x=(x_1,\ldots,x_N)$, set
\begin{equation}
 R_j(x,\lambda)=(y,\lambda),\qquad
 y_i=
 \begin{cases}
  \lfloor x_i+\tfrac12\rfloor-\tfrac12, & 1\le i\le j,\\
  x_i, & j<i\le N.
 \end{cases}
\end{equation}
The map $R_j$ is not a graph map in general, but it sends adjacent
vertices to points that differ in at most one coordinate by at most
one unit. Since $k\ell$ is even and the endpoints of the coordinate
intervals of $B$ are half-integers, $R_j$ is well defined and preserves
the vertex set of the subcomplex
$(\partial B\times T)\cup(B\times\{\base\})$. Define
\begin{equation}\label{eq:iterated-rounding}
 w_j\colon G_{k\ell}(B\times T)\longrightarrow G_k(X),\qquad
 w_j(v)=p_{(\chi(v)+j)\bmod 2}\bigl(F(R_jv)\bigr).
\end{equation}
After removing loops, $(v,j)\mapsto(\chi(v)+j)\bmod 2$ is a
two-coloring of $G_{k\ell}(B\times T)\otimes I_N$. Thus the rounding
rule switches along both grid edges and time edges. By
condition~(\ref{cond:support}), $F\circ R_j$ and hence $w_j$ vanish
on the vertices of the indicated subcomplex.

To prove that $(v,j)\mapsto w_j(v)$ is a graph map, it suffices by
Lemma~\ref{lem:two-roundings} to show that for each non-loop edge
$(v,j)\leftrightarrow(v',j')$,
\begin{equation}
 \|F(R_jv)-F(R_{j'}v')\|_\infty<\frac{1}{3k}.
\end{equation}
Write $v=(x,\lambda)$ and $v'=(x',\lambda')$. If $\lambda=\lambda'$,
the two inputs of $F$ differ in at most one coordinate of $B$ by
at most one unit. Indeed, for $j=j'$ this follows from the property
of $R_j$ above, and a step from $j$ to $j+1$ rounds $x_{j+1}$ down
by less than one unit. Thus condition~(\ref{cond:variation}) applies.
If $\lambda\ne\lambda'$, then $x=x'$ and $j=j'$. Hence $R_jv$ and
$R_jv'$ are adjacent in $G_{k\ell}(B\times T)$ and lie in a common
cube of the $1/\ell$-subdivision. The bound follows from the choice
of $\ell$.

Thus each $w_j$ is a graph map and $w_j\leftrightarrow w_{j+1}$
for $0\le j<N$.
Since $R_Nv\in(\Z+\tfrac12)^N\times T$ for every vertex $v$,
condition~(\ref{cond:lattice}) gives $w_N=\base$.

Let $\widehat{w}_j$ be the cubical map adjoint to $w_j$.
For each closed $q$-cube $\sigma$ of the $1/\ell$-subdivision,
identify $G_{k\ell}(\sigma)$ with $I_k^{\otimes q}$. For $0\le j<N$,
the formula
\begin{equation}\label{eq:rounding-prism}
 I_k^{\otimes q}\otimes I_k\longrightarrow G_k(X),\qquad
 (a,t)\longmapsto
 \begin{cases}
  w_j(a),&t=0,\\
  w_{j+1}(a),&1\le t\le k
 \end{cases}
\end{equation}
defines a graph map since $w_j\leftrightarrow w_{j+1}$.
The corresponding $(q+1)$-cube of $N_kG_k(X)$ has end faces
$\widehat{w}_j(\sigma)$ and $\widehat{w}_{j+1}(\sigma)$.
These cubes agree on common faces and are constant on prisms
over $(\partial B\times T)\cup(B\times\{\base\})$.
Their realizations therefore give a homotopy from
$|\widehat{w}_j|$ to $|\widehat{w}_{j+1}|$ relative to this
subcomplex. Concatenating these homotopies gives the desired
nullhomotopy since $w_N=\base$.
\end{proof}

Concatenating the homotopies of Claims~\ref{clm:comparison}
and~\ref{clm:contraction} gives a nullhomotopy of
$|\eta^k|\circ F$ on $B\times T$ relative to
$(\partial B\times T)\cup(B\times\{\base\})$.
Extend it by the constant value $\base$ on
$(S^N\setminus\operatorname{int}(B))\times T$.
The two homotopies agree on $\partial B\times T$, so the extension
is continuous. It is constant on
$(\{\infty\}\times T)\cup(S^N\times\{\base\})$
and therefore descends to a based nullhomotopy of
$|\eta^k|\circ\overline F$ on $S^N\wedge T$.
\end{proof}

\begin{remark}\label{rem:cubical-parameters}
Theorem~\ref{thm:rounding} also holds for any based compact
polyhedron $T$. Indeed, choose a finite triangulation $K$ of $T$
with the basepoint as a vertex. The union of coordinate faces
\begin{equation}
 \{z\in[0,1]^{V(K)}\mid \max_j z_j=1,\ \{j\mid z_j>0\}\in K\}
\end{equation}
is a finite cubical subcomplex of $\R^{V(K)}$. Dividing each
coordinate by the sum of the coordinates gives a homeomorphism
onto $|K|$. Its inverse divides the barycentric coordinates by
their maximum and sends the basepoint to a vertex. This homeomorphism
preserves conditions~(\ref{cond:support})--(\ref{cond:variation})
of Theorem~\ref{thm:rounding}.
\end{remark}

\section{The essential maps \texorpdfstring{$\alpha_i$}{αᵢ}}\label{sec:classes}

Let $P=M(\Z/3,4)$ be the Moore space with
$\widetilde H_4(P;\Z)=\Z/3$ and all other reduced integral
homology groups zero. In this section we construct essential maps
\begin{equation}\label{eq:alpha-intro}
 \alpha_i\colon \Sigma(P^{\wedge 4^i})\longrightarrow S^2\vee S^2,
 \qquad i\ge0.
\end{equation}
Two recursions account for the $4^i$ copies of $P$. The first
forms an iterated Whitehead product of $2^i$ maps
$S^6\to S^2\vee S^2$. At each input, the second recursion combines
$2^i$ copies of $P$ in pairs using a map $P\wedge P\to P$ built
from an Adams map. We then pinch the resulting copy of $P$ to $S^5$.
At the end of this section we describe the adjoint of $\alpha_i$
as an iterated Samelson product. We use this description in
Sections~\ref{sec:bracket}--\ref{sec:main-proof}.

\begin{notation}\label{not:triple}
For a based map $f\colon\Sigma A\to X$, write
$f^\#\colon A\to\Omega X$ for its adjoint.
Let $A$ and $B$ be well-pointed spaces. For based maps
$u\colon A\to\Omega X$ and $v\colon B\to\Omega X$, we write
\begin{equation}\label{eq:samelson-product}
 [u,v]\colon A\wedge B\longrightarrow\Omega X
\end{equation}
for their \emph{Samelson product}. This is a representative
of the unique based homotopy class whose pullback along
$A\times B\to A\wedge B$ is represented by the loop commutator
$u(a)v(b)u(a)^{-1}v(b)^{-1}$. Such a class exists since the
commutator is based nullhomotopic on $A\vee B$ and the inclusion
$A\vee B\hookrightarrow A\times B$ is a cofibration.
Uniqueness follows as in the proof of Lemma~\ref{lem:product}.

We define the generalized Whitehead product of the adjoints of
$u$ and $v$ to be the adjoint of $[u,v]$. Arkowitz~\cite[Definition~2.2]{Ark62} uses the commutator
$u^{-1}v^{-1}uv$. For spheres $A$ and $B$ of positive dimension
the two commutators represent the same class, since they are
conjugate and commutators in $[A\times B,\Omega X]_\ast$ are
central (see the proof of~\cite[Proposition~3.4]{Ark62}).

Let $x,y\colon S^1\to\Omega(S^2\vee S^2)$ be the adjoints of the
two wedge inclusions. Write $\ad_u v=[u,v]$. The superscript $h$
records the number of rounds of the recursion. We begin with the three maps
\begin{equation}\label{eq:initial-triple}
 \tau_j^0=\ad_x^{3-j}\ad_y^{j+1}x\colon
 S^5\longrightarrow\Omega(S^2\vee S^2),\qquad j=0,1,2.
\end{equation}
For $h\ge0$, put
\begin{equation}\label{eq:triple}
 \tau_j^{h+1}=[\tau_j^h,\tau_{j+1}^h],\qquad j=0,1,2,
\end{equation}
where $j+1$ is taken modulo $3$. Each step doubles the dimension
of the source. For $h\ge0$ and $j=0,1,2$, we denote the adjoint of
$\tau_j^h\colon S^{5\cdot 2^h}\to\Omega(S^2\vee S^2)$ by
\begin{equation}\label{eq:tau-adjoint}
 \widetilde{\tau}_j^h\colon
 S^{5\cdot 2^h+1}\longrightarrow S^2\vee S^2.
\end{equation}
\end{notation}

\begin{lemma}\label{lem:hilton}
For every $h\ge0$ and $j=0,1,2$, the map $\Omega\widetilde{\tau}_j^h$
admits a homotopy left inverse.
\end{lemma}

\begin{proof}
In this proof we also write $x,y$ for the corresponding wedge
inclusions and order them by $y<x$.
In Hilton's ordering of basic Whitehead products~\cite[pp.~154--155]{Hil55},
products of smaller weight come first. The weight $|b|$ of a product
$b$ counts the occurrences of the inclusions. For basic products $a<b$,
the bracket $[a,b]$ is basic provided that $c\le a$ whenever
$b=[c,d]$.

We claim that the three maps $\widetilde{\tau}_j^h$ are distinct
basic Whitehead products up to sign. For $h=0$, taking adjoints
in~\eqref{eq:initial-triple} gives, up to sign,
\begin{equation}
 \begin{aligned}
 \widetilde{\tau}_0^0&=[x,[x,[x,[y,x]]]],\\
 \widetilde{\tau}_1^0&=[x,[x,[y,[y,x]]]],\\
 \widetilde{\tau}_2^0&=[x,[y,[y,[y,x]]]].
 \end{aligned}
\end{equation}
Starting with $[y,x]$, we bracket on the left in nondecreasing
order, so each product is basic. They contain one, two and three
copies of $y$, respectively, so they are distinct.

For the induction step, write the three basic products at stage $h$
in increasing order as $a<b<c$. The cyclic recursion~\eqref{eq:triple}
uses each unordered pair from $\{a,b,c\}$ exactly once.
Since interchanging the entries of a Whitehead product changes at
most its sign, the three products at stage $h+1$ are, up to sign
and order,
\begin{equation}
 [a,b],\qquad [a,c],\qquad [b,c].
\end{equation}
To check Hilton's condition, write $b=[b_1,b_2]$ and $c=[c_1,c_2]$.
The initial products have weight $5$, and each step doubles the
weight, so $|a|=|b|=|c|=5\cdot 2^h$. Since weights add under
bracketing, we have
\begin{equation}
 |b_1|<|b|=|a|,\qquad |c_1|<|c|=|a|.
\end{equation}
Thus $b_1<a$ in Hilton's ordering, so $[a,b]$ is basic.
Similarly, $c_1<a<b$, so both $[a,c]$ and $[b,c]$ are basic.
The three basic products are distinct because their outermost
brackets have different pairs of entries. This completes the induction.

Let $\mathcal B$ be the ordered set of basic Whitehead products.
By the Hilton--Milnor theorem~\cite[Theorem~2.3]{BH20}, there is
a homotopy equivalence
\begin{equation}\label{eq:hilton}
 \prod_{b\in\mathcal B}^{\prime}\Omega S^{|b|+1}
 \xrightarrow{\ \simeq\ }\Omega(S^2\vee S^2),
\end{equation}
where the prime denotes the weak product. The restriction to the
factor indexed by $b$ is $\Omega b$. Since $\widetilde{\tau}_j^h$
is a basic Whitehead product up to sign, projection onto the
corresponding factor gives the required homotopy left inverse
after correcting the sign by a reflection if necessary.
\end{proof}

\begin{notation}\label{not:moore}
Let $Q=M(\Z/3,3)$ be the $4$-dimensional mod-$3$ Moore space,
defined as the homotopy cofiber of a map of degree $3$ on $S^3$.
Suspending the cofiber sequence gives the mod-$3$ Moore space
$P=\Sigma Q$ and the homotopy cofiber sequence
\begin{equation}\label{eq:moore-cofiber}
 S^4\xrightarrow{3}S^4\xrightarrow{\iota}P\xrightarrow{q}S^5.
\end{equation}
Here the first map has degree $3$, $\iota$ includes the bottom
sphere, and $q$ is the pinch map. We use reduced complex
$K$-cohomology, graded modulo two by Bott periodicity.
For $j\ge0$, let $e_j$ be the $j$-fold suspension of the unit in
$\widetilde K^0(S^0)\cong\Z$. Thus
\begin{equation}
 \widetilde K^j(S^j)=\Z e_j,\qquad \widetilde K^{j+1}(S^j)=0.
\end{equation}
The cofiber sequence \eqref{eq:moore-cofiber} gives an exact sequence
\begin{equation}
 0\longrightarrow\widetilde K^0(P)\longrightarrow\Z
 \xrightarrow{3}\Z\xrightarrow{q^*}\widetilde K^1(P)\longrightarrow0.
\end{equation}
Consequently,
\begin{equation}\label{eq:moore-k-groups}
 \widetilde K^0(P)=0,\qquad
 \widetilde K^1(P)\cong\Z/3,\qquad q^*e_5\ne0.
\end{equation}
We call a based map a \emph{$K$-equivalence} if it induces an
isomorphism in both degrees.
\end{notation}

\begin{definition}\label{def:rho-mu}
Smashing~\eqref{eq:moore-cofiber} with $P$ gives a cofiber sequence
\begin{equation}\label{eq:smashed-cofiber}
 \Sigma^4P\xrightarrow{3}\Sigma^4P
 \xrightarrow{\ \iota\wedge 1_P\ }P\wedge P
 \xrightarrow{\ q\wedge 1_P\ }\Sigma^5P .
\end{equation}
The first map is nullhomotopic by
Neisendorfer~\cite[Theorem~4.1 and its proof]{Nei13}.
Choose a splitting
\begin{equation}\label{eq:moore}
 P\wedge P\simeq\Sigma^4P\vee\Sigma^5P
\end{equation}
under which $\iota\wedge1_P$ is the inclusion of the first summand
and $q\wedge1_P$ is the projection onto the second summand.
Let $\rho$ be the projection onto the first summand. Thus
\begin{equation}\label{eq:rho}
 \rho\colon P\wedge P\longrightarrow\Sigma^4P,\qquad
 \rho\circ(\iota\wedge1_P)\simeq 1_{\Sigma^4P}.
\end{equation}
We chose the bottom cell of $P$ in dimension $4$ to match the
period of the mod-$3$ Adams map. Since $P$ has dimension $5$,
we can choose an unstable Adams map $v\colon\Sigma^4P\to P$
which is a $K$-equivalence~\cite[Section~6, pp.~2406--2407]{ACL23}
(see also~\cite[Theorem~1.7]{Ada66}). Define
\begin{equation}\label{eq:mu}
 \mu\colon P\wedge P\xrightarrow{\ \rho\ }\Sigma^4P\xrightarrow{\ v\ }P.
\end{equation}
\end{definition}

\begin{remark}\label{rem:moore-multiplication}
To relate $\rho$ to the classical multiplication on the mod-$3$
Moore spectrum $M=\Sigma^{-4}\Sigma^\infty P$, let
$i\colon\mathbb S\to M$ be the map of spectra induced by $\iota$.
In the stable homotopy category, \eqref{eq:rho} gives
\begin{equation}\label{eq:moore-multiplication}
 m=\Sigma^{-8}\Sigma^\infty\rho\colon M\wedge M\longrightarrow M,
 \qquad m\circ(i\wedge 1_M)=1_M.
\end{equation}
By Oka~\cite[Theorem~2(a) and the discussion following Definition~3]{Oka84},
this identity characterizes the unique unital multiplication on $M$.
\end{remark}

\begin{lemma}\label{lem:mu}
For every $t\ge1$, the map
$q^{\wedge t}\colon P^{\wedge t}\to S^{5t}$ induces a nonzero
homomorphism in reduced complex $K$-cohomology.
For every finite based CW complex $Z$, the homomorphism
\begin{equation}\label{eq:mu-injective}
 (\mu\wedge1_Z)^*\colon\widetilde K^*(P\wedge Z)
 \longrightarrow\widetilde K^*(P\wedge P\wedge Z)
\end{equation}
is a split injection.
\end{lemma}

\begin{proof}
For $t=1$ the first assertion is~\eqref{eq:moore-k-groups}.
For $t\ge2$ factor $q^{\wedge t}$ as
\begin{equation}
 P^{\wedge t}\xrightarrow{\ q\wedge1_{P^{\wedge(t-1)}}\ }
 \Sigma^5(P^{\wedge(t-1)})
 \xrightarrow{\ \Sigma^5(q^{\wedge(t-1)})\ } S^{5t}.
\end{equation}
The first arrow is the smash product of the second projection
$q\wedge 1_P$ in~\eqref{eq:moore} with $1_{P^{\wedge(t-2)}}$,
where $P^{\wedge 0}=S^0$.
It therefore has a homotopy section and induces an injection in
reduced $K$-cohomology.
The assertion follows by induction and the suspension isomorphism.

For the second assertion, \eqref{eq:rho} and~\eqref{eq:mu} give
\begin{equation}
 (\mu\wedge1_Z)\circ(\iota\wedge1_P\wedge1_Z)\simeq v\wedge1_Z.
\end{equation}
Since $v$ is a $K$-equivalence, so is $v\wedge1_Z$ by naturality
of the splitting for products and the K\"unneth exact
sequence~\cite[Corollaries~2.4.8 and~2.7.15]{Ati67}.
Thus $(\iota\wedge1_P\wedge1_Z)^*\circ(\mu\wedge1_Z)^*$ is an
isomorphism, so $(\mu\wedge1_Z)^*$ is a split injection.
\end{proof}

\begin{construction}\label{con:direct}
For every power of two $b$, define the balanced product
\begin{equation}\label{eq:balanced}
 \mu_b\colon P^{\wedge b}\longrightarrow P,\qquad
 \mu_1=1_P,\qquad \mu_{2b}=\mu\circ(\mu_b\wedge\mu_b).
\end{equation}
This recursion fixes the bracketing and requires no associativity
assumption on $\mu$.

For $i\ge0$, divide the $4^i$ copies of $P$ into $2^i$ consecutive
blocks of $2^i$ factors each. Apply $q\circ\mu_{2^i}$ to each block,
suspend the smash product of the resulting maps, and compose with
$\widetilde\tau_0^i$ from~\eqref{eq:tau-adjoint}. Thus we define
\begin{equation}\label{eq:alpha-i}
 \alpha_i\colon \Sigma(P^{\wedge 4^i})
 \xrightarrow{\ \Sigma\bigl((q\circ\mu_{2^i})^{\wedge 2^i}\bigr)\ }
 S^{5\cdot 2^i+1}
 \xrightarrow{\ \widetilde\tau_0^i\ } S^2\vee S^2 .
\end{equation}
For instance,
\begin{equation}
 \alpha_0=\widetilde\tau_0^0\circ\Sigma q,\qquad
 \alpha_1=\widetilde\tau_0^1\circ\Sigma\bigl((q\circ\mu)\wedge(q\circ\mu)\bigr).
\end{equation}
\end{construction}

\begin{proposition}\label{prop:essential}
For every $i\ge0$, the map $\alpha_i$ is essential.
\end{proposition}

\begin{proof}
In $(q\circ\mu_{2^i})^{\wedge 2^i}$ we may perform all the
multiplications before applying the pinch maps. Each multiplication
is $\mu$ smashed with identities on the remaining factors, up to
a permutation. By Lemma~\ref{lem:mu}, each induces an injection
in reduced $K$-cohomology. The same lemma gives
$(q^{\wedge 2^i})^*e_{5\cdot 2^i}\ne0$. Hence
\begin{equation}\label{eq:detected-class}
 \bigl((q\circ\mu_{2^i})^{\wedge 2^i}\bigr)^*e_{5\cdot 2^i}
 \ne0\quad\text{in }\widetilde K^{5\cdot 2^i}(P^{\wedge 4^i}).
\end{equation}
By the suspension isomorphism the first arrow
in~\eqref{eq:alpha-i} is essential.

Naturality of the suspension--loop adjunction gives
\begin{equation}
 \alpha_i^\#=(\Omega\widetilde\tau_0^i)\circ
 \bigl(\Sigma((q\circ\mu_{2^i})^{\wedge 2^i})\bigr)^\# .
\end{equation}
By Lemma~\ref{lem:hilton}, $\Omega\widetilde\tau_0^i$ has a homotopy
left inverse. Thus neither $\alpha_i^\#$ nor $\alpha_i$ is based
nullhomotopic. Since $S^2\vee S^2$ is simply connected, $\alpha_i$
is essential.
\end{proof}

\begin{notation}\label{not:beta}
For $i\ge0$ and $j=0,1,2$, define
\begin{equation}\label{eq:beta-ji}
 \beta_{j,i}^0\colon P^{\wedge 2^i}
 \xrightarrow{\ \mu_{2^i}\ } P
 \xrightarrow{\ q\ } S^5
 \xrightarrow{\ \tau_j^0\ } \Omega(S^2\vee S^2).
\end{equation}
For $h\ge0$, put
\begin{equation}\label{eq:samelson-round}
 \beta_{j,i}^{h+1}=[\beta_{j,i}^h,\beta_{j+1,i}^h],
 \qquad j=0,1,2,
\end{equation}
where $j+1$ is taken modulo $3$. Thus after $h$ rounds of
Samelson products we have three maps
\begin{equation}\label{eq:beta-domain}
 \beta_{j,i}^h\colon P^{\wedge 2^{i+h}}\longrightarrow
 \Omega(S^2\vee S^2),\qquad j=0,1,2.
\end{equation}
\end{notation}

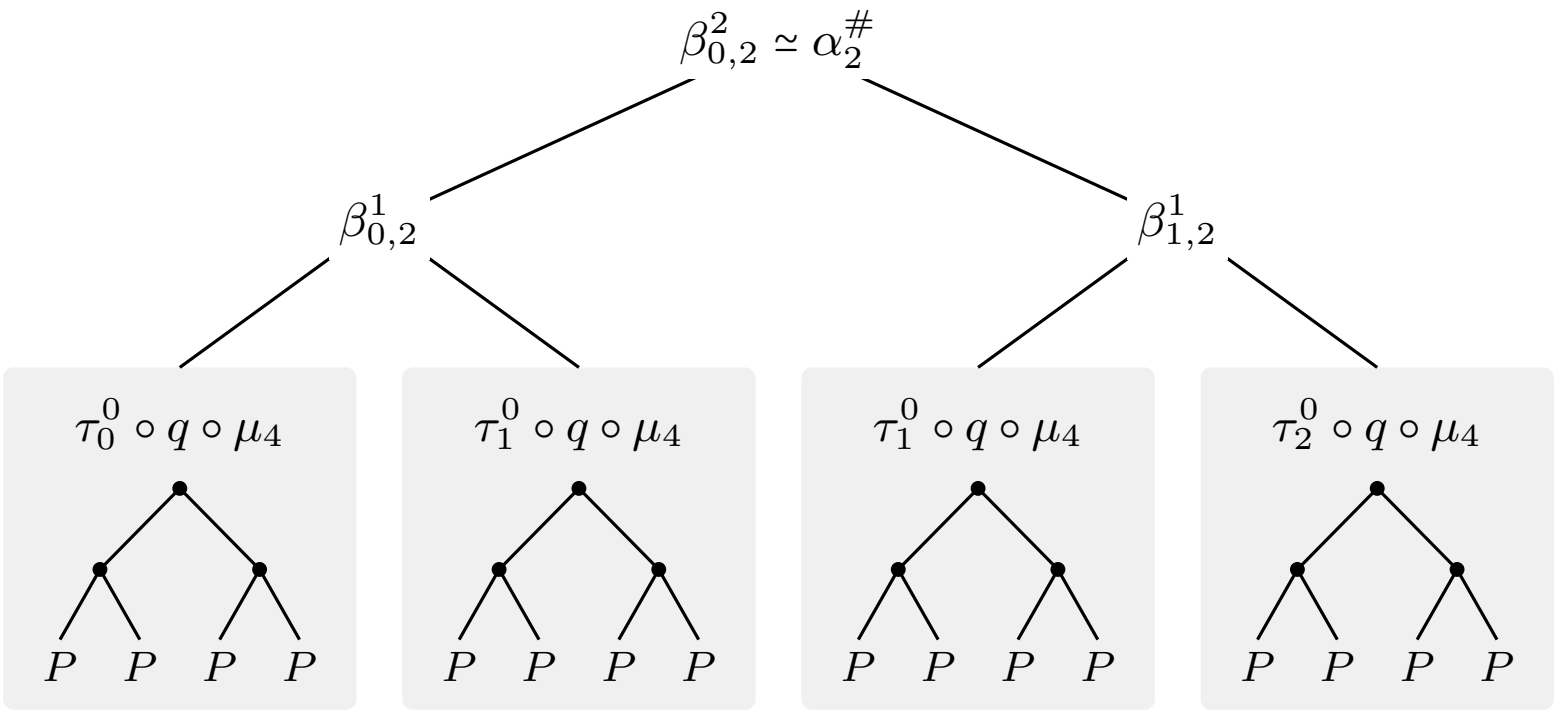
\begin{figure}[!htbp]
\centering
\begin{tikzpicture}[x=.66cm,y=.8cm,font=\small,>=Stealth,
    joinedge/.style={line width=.6pt,line join=round},
    bracket/.style={fill=white,inner sep=1.8pt}]
  \foreach \c/\j in {1.5/0,5.5/1,9.5/1,13.5/2}{
    \begin{scope}[shift={(\c,0)}]
      \fill[black!6,rounded corners=2pt] (-1.77,-.36) rectangle (1.77,2.47);
      \foreach \u in {-1.2,-.4,.4,1.2}
        \node[inner sep=0pt,font=\footnotesize] at (\u,0) {$P$};
      \draw[joinedge] (-1.2,.22)--(-.8,.8)--(-.4,.22)
                      (.4,.22)--(.8,.8)--(1.2,.22);
      \draw[joinedge] (-.8,.8)--(0,1.47)--(.8,.8);
      \fill (-.8,.8) circle (1.4pt) (.8,.8) circle (1.4pt)
            (0,1.47) circle (1.4pt);
      \node at (0,2) {$\tau_{\j}^0\circ q\circ\mu_4$};
    \end{scope}
  }
  \foreach \c/\j in {3.5/0,11.5/1}{
    \draw[joinedge] (\c-2,2.47)--(\c,3.67)--(\c+2,2.47);
    \draw[joinedge] (\c,3.67)--(7.5,5.18);
    \node[bracket] at (\c,3.67) {$\beta_{\j,2}^1$};
  }
  \node[bracket] at (7.5,5.18) {$\beta_{0,2}^2\simeq\alpha_2^\#$};
\end{tikzpicture}
\caption{The two recursions for $i=2$, read upwards. Each shaded
block combines four copies of $P$ using $\mu$, then applies
$q\colon P\to S^5$ and $\tau_j^0$. The four resulting maps have
indices $0,1,1,2$ in that order. Each fork above the blocks takes
the Samelson product of the two maps below it.}
\label{fig:dhh-two-recursions}
\end{figure}

Figure~\ref{fig:dhh-two-recursions} illustrates the construction of
$\beta_{0,2}^2$. The next lemma identifies this map with $\alpha_2^\#$
up to homotopy.

\begin{lemma}[Samelson product description of $\alpha_i$]\label{lem:alpha-samelson}
For all $h,i\ge0$ and $j=0,1,2$, we have
\begin{equation}\label{eq:beta-tau}
 \beta_{j,i}^h\simeq
 \tau_j^h\circ(q\circ\mu_{2^i})^{\wedge 2^h}.
\end{equation}
In particular,
\begin{equation}\label{eq:alpha-beta}
 \alpha_i^\#\simeq\beta_{0,i}^i.
\end{equation}
\end{lemma}

\begin{proof}
The case $h=0$ is~\eqref{eq:beta-ji}. Assuming~\eqref{eq:beta-tau}
for $h$, naturality of the Samelson product gives
\begin{equation}
 \begin{aligned}
 \beta_{j,i}^{h+1}
 &=[\beta_{j,i}^h,\beta_{j+1,i}^h]\\
 &\simeq [\tau_j^h,\tau_{j+1}^h]\circ(q\circ\mu_{2^i})^{\wedge 2^{h+1}}\\
 &=\tau_j^{h+1}\circ(q\circ\mu_{2^i})^{\wedge 2^{h+1}},
 \end{aligned}
\end{equation}
where the last equality is~\eqref{eq:triple}.
For $h=i$ and $j=0$, the right-hand side of~\eqref{eq:beta-tau}
is the adjoint of~\eqref{eq:alpha-i}.
\end{proof}

\section{Admissible maps and Samelson products}\label{sec:bracket}

In this section we introduce the notion of an $(L,C)$-admissible map
\begin{equation}\label{eq:admissible-intro}
 F\colon\R^{n+1}\times\R^m\times T\longrightarrow X.
\end{equation}
Throughout this section, $L$ and $C$ are positive real numbers,
$n\ge0$ and $m\ge1$ are integers, $T$ is a well-pointed compact
metric space, and $(X,d_X)$ is a metric space with basepoint~$\base$.
Recall that $T$ is \emph{well-pointed} if the inclusion
$\{\base\}\hookrightarrow T$ is a cofibration, i.e., has the
homotopy extension property.
After compactifying the real coordinates, we take the adjoint
in the first coordinate to obtain a based map
\begin{equation}\label{eq:adjoint-intro}
 F^\#\colon S^n\wedge S^m\wedge T\longrightarrow\Omega X.
\end{equation}
For $n\ge1$, we combine two such maps $F$ and $G$ into a
$(2L,C)$-admissible map
\begin{equation}\label{eq:double-bracket-intro}
 \lsem F,G\rsem\colon
 \R^n\times\R^{2m}\times\Sigma^{n+1}(T^{\wedge 2})
 \longrightarrow X.
\end{equation}
We show that, with a suitable ordering of the suspension coordinates,
its adjoint represents the Samelson product of $F^\#$ and $G^\#$,
\begin{equation}\label{eq:bracket-intro}
 \lsem F,G\rsem^\#\simeq[F^\#,G^\#]
 \colon(\Sigma^{n+m}T)^{\wedge 2}\longrightarrow\Omega X.
\end{equation}
We also obtain an estimate for the support of $\lsem F,G\rsem$
in terms of the supports of $F$ and $G$. Iterating this estimate
will play a key role in the proof of the main theorem.

\begin{definition}[$(L,C)$-admissible maps]\label{def:admissible}
A continuous map $F$ of the form~\eqref{eq:admissible-intro}
is called \emph{$(L,C)$-admissible} if it satisfies the
following two conditions.
\renewcommand{\theenumi}{\roman{enumi}}
\begin{enumerate}
\item\label{cond:admissible-support}
The support of $F$ is compact and satisfies
\begin{equation}\label{eq:admissible-support}
 \operatorname{supp}(F)\subseteq[-L,L]^{n+1}\times\R^m\times(T\setminus\{\base\}).
\end{equation}
\item\label{cond:admissible-variation}
For all $w,w'\in\R^{n+1}$, $x,x'\in\R^m$ and $\lambda\in T$, we have
\begin{equation}\label{eq:admissible}
 d_X\bigl(F(w,x,\lambda),F(w',x',\lambda)\bigr)
 \le C\max\{\|w-w'\|_\infty,\|x-x'\|_1\}.
\end{equation}
\end{enumerate}
In particular, $F(w,x,\lambda)=\base$ if $w\in\partial[-L,L]^{n+1}$
or if $\lambda$ is sufficiently close to the basepoint of $T$.
\end{definition}

\begin{remark}\label{rem:choice-of-norms}
In~\eqref{eq:admissible} we use the $\ell_\infty$-norm on $w$ and
the $\ell_1$-norm on $x$ to simplify the estimates below.
\end{remark}

\begin{definition}\label{def:map-adjoint}
Let $F\colon\R^{n+1}\times\R^m\times T\to X$
be an $(L,C)$-admissible map.
Compactify each real coordinate by adding a point at infinity.
By~\eqref{eq:admissible-support}, $F$ extends by $\base$ at infinity
and vanishes when the $T$-coordinate is $\base$. It therefore
induces a map $S^{n+1}\wedge S^m\wedge T\to X$.
Taking the adjoint in the first coordinate of $\R^{n+1}$ gives
\begin{equation}\label{eq:map-adjoint}
 F^\#\colon S^n\wedge S^m\wedge T
 \longrightarrow\Omega X.
\end{equation}
\end{definition}

\begin{figure}[!htbp]
\centering
\begin{tikzpicture}[x=1.72cm,y=1.72cm,>=Stealth,
                    every node/.style={font=\small}]
 \begin{scope}
  \draw[->] (0,0) -- node[above] {$F^\#(A)$} (1,0);
  \draw[->] (1,0) -- node[right] {$G^\#(B)$} (1,1);
  \draw[->] (1,1) -- node[below] {$F^\#(A)^{-1}$} (0,1);
  \draw[->] (0,1) -- node[left] {$G^\#(B)^{-1}$} (0,0);
  \fill (0,0) circle (1.7pt);
  \node[below=3pt] at (.5,0) {$\delta=0$};
 \end{scope}
 \begin{scope}[xshift=4.5cm]
  \draw[dashed] (0,0) rectangle (1,1);
  \draw[dotted] (0,.5) -- (1,.5) (.5,0) -- (.5,1);
  \draw[->] (0,0) -- (.5,0);
  \draw[->] (.5,0) -- (.5,.5);
  \draw[->] (.5,.5) -- (0,.5);
  \draw[->] (0,.5) -- (0,0);
  \fill (0,0) circle (1.7pt);
  \node[below=3pt] at (.5,0) {$\delta=L$};
 \end{scope}
 \begin{scope}[xshift=9cm]
  \draw[dashed] (0,0) rectangle (1,1);
  \fill (0,0) circle (1.7pt);
  \node[below=3pt] at (.5,0) {$\delta=2L$};
 \end{scope}
\end{tikzpicture}
\caption{The two loop times in~\eqref{eq:loop-times}. As $\delta$
increases from $0$ to $2L$, the square shrinks to its lower left corner.}
\label{fig:loop-times}
\end{figure}
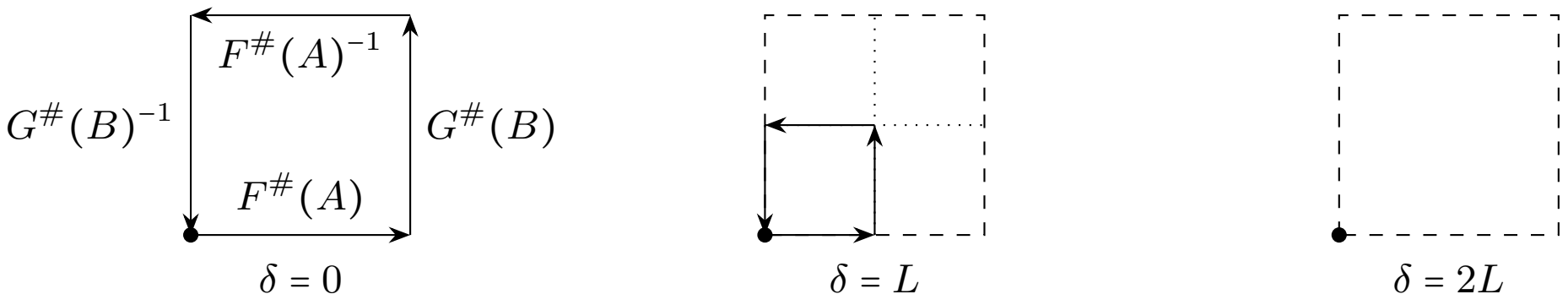

\begin{construction}\label{con:product}
Let
\begin{equation}\label{eq:samelson-inputs}
 F,G\colon\R^{n+1}\times\R^m\times T\longrightarrow X
\end{equation}
be $(L,C)$-admissible maps with $n\ge1$. Write $F(t,A)$ and $G(t,B)$ with
$t$ the first real coordinate and
$A,B\in\R^n\times\R^m\times T$.
Let $S$ be the projection of $\operatorname{supp}(F)\cup\operatorname{supp}(G)$
onto this product along $t$. Equip the product with the maximum
of the $\ell_\infty$-metric on $\R^n$, the $\ell_1$-metric on
$\R^m$ and a compatible metric on $T$. Since $S$ is compact and
disjoint from $\R^{n+m}\times\{\base\}$, we can rescale the metric
on $T$ so that the distance between these sets exceeds $2L$.
Put
\begin{equation}\label{eq:cutoff}
 \delta=\delta(A,B)=\min\bigl\{2L,\max\{\operatorname{dist}(A,S),
 \operatorname{dist}(B,S)\}\bigr\}.
\end{equation}
Take $\delta=2L$ if $S$ is empty.

Let $(\gamma_1(t),\gamma_2(t))$ traverse the boundary of $[-L,L]^2$ once
counterclockwise at unit speed for $t\in[-4L,4L]$, starting at
the lower left corner and staying there for all other $t$. Put
\begin{equation}\label{eq:loop-times}
 \gamma_{i,\delta}(t)=\min\{\gamma_i(t),L-\delta\},\qquad i=1,2.
\end{equation}
With $\nabla\colon X\vee X\to X$ the fold map, define
\begin{equation}\label{eq:commutator}
 K(A,B)(t)=\nabla\bigl(F(\gamma_{1,\delta}(t),A),
 G(\gamma_{2,\delta}(t),B)\bigr).
\end{equation}
The pair lies in the wedge. If $\delta=0$, one time is an endpoint
of $[-L,L]$. If $\delta>0$, one input lies outside $S$ and its
loop is constant. Figure~\ref{fig:loop-times} shows how the two loop
times in~\eqref{eq:loop-times} vary with $\delta$.
\end{construction}

As we shall see in Lemma~\ref{lem:product}, the map $K$
already represents the Samelson product of $F^\#$ and $G^\#$ and satisfies the required Lipschitz bound. However, we need to iterate this construction while controlling the growth of the support. There are two difficulties. First, the loop time of $K$ ranges over $[-4L,4L]$. Second, combining two independent vectors of Euclidean norm at most $R$ gives a vector of Euclidean norm at most $\sqrt{2}R$ in twice the dimension. Iterating this estimate would lose the gain from the increasing dimension needed in Section~\ref{sec:main-proof}.

To overcome these difficulties, we introduce a linear change of coordinates and choose a new loop coordinate. The resulting construction doubles the dimension of the second block while preserving its Euclidean support radius, up to an additional $\ell_1$-error, and increases $L$ by only a factor of two.

\begin{definition}\label{def:double-bracket}
With $F,G$ and $K$ as in Construction~\ref{con:product}, define
\begin{equation}\label{eq:bracket-domain}
 \lsem F,G\rsem\colon
 \R^n\times\R^{2m}\times\Sigma^{n+1}(T^{\wedge 2})
 \longrightarrow X.
\end{equation}
For $w,z\in\R^n$, $x,y\in\R^m$, $t\in\R$ and $\lambda,\lambda'\in T\setminus\{\base\}$,
put
\begin{equation}\label{eq:substitution}
 \begin{gathered}
 \lsem F,G\rsem\bigl(w,(x,y),(t,z)\wedge\lambda\wedge\lambda'\bigr)
 =K(A,B)(t),\\
 A=(w+z,x+y,\lambda),\qquad B=(w-z,x-y,\lambda').
 \end{gathered}
\end{equation}
Here $S^{n+1}$ is the one-point compactification of
$\R\times\R^n$. We set $\lsem F,G\rsem(w,(x,y),\base)=\base$.
The notation suppresses the choice of $L$ and of the rescaled metric
on $T$.

The loop time for $\lsem F,G\rsem^\#$ is $w_1$. Write
$w=(w_1,\bar w)$. To compare this adjoint with the Samelson
product we fix the identification
\begin{equation}\label{eq:bracket-identification}
 \Sigma^{2(n+m)}(T^{\wedge 2})\cong(\Sigma^{n+m}T)^{\wedge 2}
\end{equation}
that groups the remaining real coordinates into the two blocks
$(\bar w,x,t)$ and $(z,y)$, paired with $\lambda$ and $\lambda'$,
respectively.
\end{definition}

\begin{proposition}\label{prop:iteration}
Let $F,G$ be as in Construction~\ref{con:product}. Then for every
choice of metric on $T$ allowed there, the map $\lsem F,G\rsem$ is
$(2L,C)$-admissible and, under the identification
\eqref{eq:bracket-identification}, we have
\begin{equation}\label{eq:samelson-representative}
 \lsem F,G\rsem^\#\simeq[F^\#,G^\#].
\end{equation}
\end{proposition}

To prove Proposition~\ref{prop:iteration}, we first establish
the corresponding properties of $K$.

\begin{lemma}\label{lem:product}
Formula \eqref{eq:commutator} defines a map
\begin{equation}\label{eq:samelson-map}
 K\colon(\Sigma^{n+m}T)^{\wedge 2}\longrightarrow\Omega X
\end{equation}
representing $[F^\#,G^\#]$. For fixed $T$-coordinates of $A$ and $B$,
the map $(A,B,t)\mapsto K(A,B)(t)$ is $C$-Lipschitz for the
maximum of the two input metrics and the time metric.
Wherever $K(A,B)(t)\ne\base$, one of $A,B$ belongs to $S$ and the
other is at distance less than $2L$ from $S$.
\end{lemma}

\begin{proof}
Put $Y=\Sigma^{n+m}T$. By Definition~\ref{def:map-adjoint},
$F^\#(A)$ and $G^\#(B)$ are the loops $t\mapsto F(t,A)$ and
$t\mapsto G(t,B)$ on the compactified real line.
The closed $2L$-neighborhood of $S$ is compact and disjoint from
$\R^{n+m}\times\{\base\}$. Since $\delta=2L$ unless both inputs lie
in this neighborhood, $\delta$ extends continuously to $Y\times Y$
with value $2L$ on $Y\vee Y$.
When $\delta=2L$, both times in~\eqref{eq:loop-times} equal $-L$.
Thus $K$ is constant on $Y\vee Y$ and descends to $Y\wedge Y$.
If $K(A,B)(t)\ne\base$, at least one input belongs to $S$ and
$\delta<2L$, which gives the support assertion by~\eqref{eq:cutoff}.

Fix the two $T$-coordinates and write $\Phi(p)=K(A,B)(t)$, where
$p$ consists of the real coordinates of $(t,A,B)$. Write
$\|\cdot\|$ for the maximum of the corresponding norms.
Since distance to a set is $1$-Lipschitz and both minimum and
maximum are nonexpanding for the maximum metric, $\delta$ and
the two times in~\eqref{eq:loop-times} are $1$-Lipschitz.
By~\eqref{eq:admissible}, each entry of the pair
in~\eqref{eq:commutator} is therefore $C$-Lipschitz.

If the pairs at $p$ and $p'$ lie in the same summand of $X\vee X$,
the estimate for the corresponding entry gives the desired bound
for $\Phi$. Otherwise, the preimages of the two summands on the
segment $[p,p']$ form a cover by two nonempty closed sets.
By connectedness they meet at some $z\in[p,p']$, where both
entries equal $\base$. The triangle inequality and the estimates
for $(p,z)$ and $(z,p')$ now give
\begin{equation}\label{eq:fold-estimate}
 d_X\bigl(\Phi(p),\Phi(p')\bigr)
 \le C\bigl(\|p-z\|+\|z-p'\|\bigr)
 =C\|p-p'\|.
\end{equation}

To identify the class, replace $\delta$ by $(1-\theta)\delta$ for
$0\le\theta\le1$ on $Y\times Y$. The fold remains defined, since
whenever the times are changed at least one loop is constant.
At $\theta=1$, traversing the four sides of the square in
Figure~\ref{fig:loop-times} gives, up to reparametrization, the commutator
\begin{equation}\label{eq:loop-commutator}
 F^\#(A)\,G^\#(B)\,F^\#(A)^{-1}\,G^\#(B)^{-1}.
\end{equation}
Here we read both loops on $[-L,L]$ since they are constant
outside this interval. The homotopy fixes $(\base,\base)$ but
need not fix the two axes.

We adapt the proof of Arkowitz's lemma~\cite[Lemma~2.1]{Ark62}.
Since $T$ is well-pointed, so is $Y=\Sigma^{n+m}T$. Thus
$i\colon Y\vee Y\hookrightarrow Y\times Y$ is a cofibration,
being the pushout product of $\{\base\}\hookrightarrow Y$ with itself.
If $p_1,p_2\colon Y\times Y\to Y$ are the projections, then
$(\Sigma p_1\vee\Sigma p_2)\circ\mathrm{pinch}$ is a homotopy
left inverse of $\Sigma i$. Hence the connecting map
$Y\wedge Y\to\Sigma(Y\vee Y)$ is nullhomotopic, since its composite
with $\Sigma i$ is nullhomotopic. By exactness of the Puppe sequence,
the quotient $q\colon Y\times Y\to Y\wedge Y$ induces an injective
homomorphism
\begin{equation}\label{eq:smash-injection}
 q^\ast\colon [Y\wedge Y,\Omega X]_\ast\hookrightarrow
 [Y\times Y,\Omega X]_\ast .
\end{equation}
The homotopy above shows that $q^\ast[K]$ is the class of the
commutator~\eqref{eq:loop-commutator}. By~\eqref{eq:smash-injection},
this determines $[K]$ uniquely, so $K$ represents $[F^\#,G^\#]$.
\end{proof}

\begin{proof}[Proof of Proposition~\ref{prop:iteration}]
Write $H=\lsem F,G\rsem$.
The new parameter space $\Sigma^{n+1}(T^{\wedge 2})$ is again
well-pointed, compact and metrizable, since finite smash products
preserve these properties.
Wherever $H\ne\base$, we have $|t|\le4L$. By Lemma~\ref{lem:product},
one of $A,B$ in~\eqref{eq:substitution} belongs to $S$ and the
other lies within distance $2L$ of $S$. Both therefore stay in
a compact set disjoint from $\R^{n+m}\times\{\base\}$. Since the
linear change of real coordinates in~\eqref{eq:substitution} is
invertible, the nonzero locus of $H$ lies in a compact set disjoint
from the basepoint slice. Thus the extension by $\base$ in
Definition~\ref{def:double-bracket} is continuous and has compact
support. One of $w+z,w-z$ has $\ell_\infty$-norm at most $L$ and
the other at most $3L$, so their average $w$ lies in $[-2L,2L]^n$.
This gives~\eqref{eq:admissible-support} with $2L$ in place of $L$.

For fixed $t,z,\lambda,\lambda'$, both inputs in~\eqref{eq:substitution}
move by at most
\begin{equation}
 \max\{\|\Delta w\|_\infty,\|\Delta x\|_1+\|\Delta y\|_1\}.
\end{equation}
Hence Lemma~\ref{lem:product} gives~\eqref{eq:admissible} for $H$,
so $H$ is $(2L,C)$-admissible.

It remains to identify $H^\#$. We compare the adjoints of $H^\#$ and $K$ on
$\Sigma^{2(n+m)+1}(T^{\wedge 2})$ using~\eqref{eq:bracket-identification}.
Put $U=(w,x)$ and $V=(z,y)$ in $\R^{n+m}$. Restoring the loop
coordinate $w_1$ in front of the blocks $(\bar w,x,t)$ and $(z,y)$
gives the order $(U,t,V)$. The loop time for $K$ is $t$, and its
two inputs have real coordinates $U+V$ and $U-V$.
Thus, by~\eqref{eq:substitution}, the adjoint of $H^\#$ is obtained
from that of $K$ by precomposing in the sphere factor with the
compactification of
\begin{equation}\label{eq:loop-coordinates}
 (U,t,V)\longmapsto(t,U+V,U-V).
\end{equation}
Moving $t$ to the front contributes the sign $(-1)^{n+m}$, and
the sum and difference map has determinant $(-2)^{n+m}$.
Hence~\eqref{eq:loop-coordinates} has determinant $2^{n+m}>0$.
Its compactification has degree one and is based homotopic to
the identity. Thus $H^\#\simeq K$, and Lemma~\ref{lem:product}
gives~\eqref{eq:samelson-representative}.
\end{proof}

\begin{proposition}[Support estimate]\label{prop:bracket-support}
Let $F,G$ be as in Construction~\ref{con:product}. Write $B_i(R)$
for the closed $\ell_i$-ball of radius $R$ about the origin and
$+$ for Minkowski addition. Suppose that $R,b\ge0$ and
\begin{equation}\label{eq:samelson-input-support}
 \operatorname{supp}(F)\cup\operatorname{supp}(G)
 \subseteq\R^{n+1}\times\bigl(B_2(R)+B_1(b)\bigr)\times T.
\end{equation}
Then for every choice of metric on $T$ allowed in
Construction~\ref{con:product}, we have
\begin{equation}\label{eq:samelson-output-support}
 \operatorname{supp}(\lsem F,G\rsem)
 \subseteq\R^n\times\bigl(B_2(R)+B_1(2b+2L)\bigr)
 \times\Sigma^{n+1}(T^{\wedge 2}).
\end{equation}
\end{proposition}

\begin{figure}[!htbp]
\centering
\begin{tikzpicture}[x=1.24cm,y=1.24cm,>=Stealth,font=\small,
   refcircle/.style={draw=black!62,densely dashed,line width=.5pt},
   region/.style={fill=black!8,draw=black,line width=.78pt},
   highlight/.style={draw=black,line width=1.05pt},
   guide/.style={draw=black!45,line width=.4pt}]
  \draw[refcircle] (0,0) circle (1.75362cm);
  \draw[region] (-1,-1) rectangle (1,1);
  \draw[guide,->] (-1.53,0)--(1.59,0) node[black,right] {$u_+$};
  \draw[guide,->] (0,-1.51)--(0,1.57) node[black,above] {$u_-$};
  \draw[highlight] (0,0)--(1,1)
    node[pos=.55,sloped,above=1pt,inner sep=1pt] {$\sqrt{2}\,R$};
  \fill (0,0) circle (1.2pt) (1,1) circle (2.2pt);
  \node[anchor=south west,inner sep=2pt] at (1,1) {$(R,R)$};
  \draw[->,line width=.75pt] (2.22,0)--(3.38,0)
     node[midway,above=2pt] {$\Lambda$};
  \begin{scope}[xshift=7.02cm]
    \draw[refcircle] (0,0) circle (1.24cm);
    \draw[region] (1,0)--(0,1)--(-1,0)--(0,-1)--cycle;
    \draw[guide,->] (-1.53,0)--(1.59,0) node[black,right] {$x_0$};
    \draw[guide,->] (0,-1.51)--(0,1.57) node[black,above] {$y_0$};
    \draw[highlight] (0,0)--(1,0) node[midway,above=1pt] {$R$};
    \fill (0,0) circle (1.2pt) (1,0) circle (2.2pt);
    \node[anchor=south west,inner sep=2pt] at (1,0) {$(R,0)$};
  \end{scope}
\end{tikzpicture}
\caption{The Euclidean part of the support estimate for $m=1$.
The map $(u_+,u_-)\mapsto(x_0,y_0)=\tfrac12(u_++u_-,u_+-u_-)$
sends the shaded square onto the shaded diamond. The dashed circles have radii
$\sqrt{2}\,R$ and $R$, respectively. The $\ell_1$-errors are omitted.}
\label{fig:dhh-support}
\end{figure}
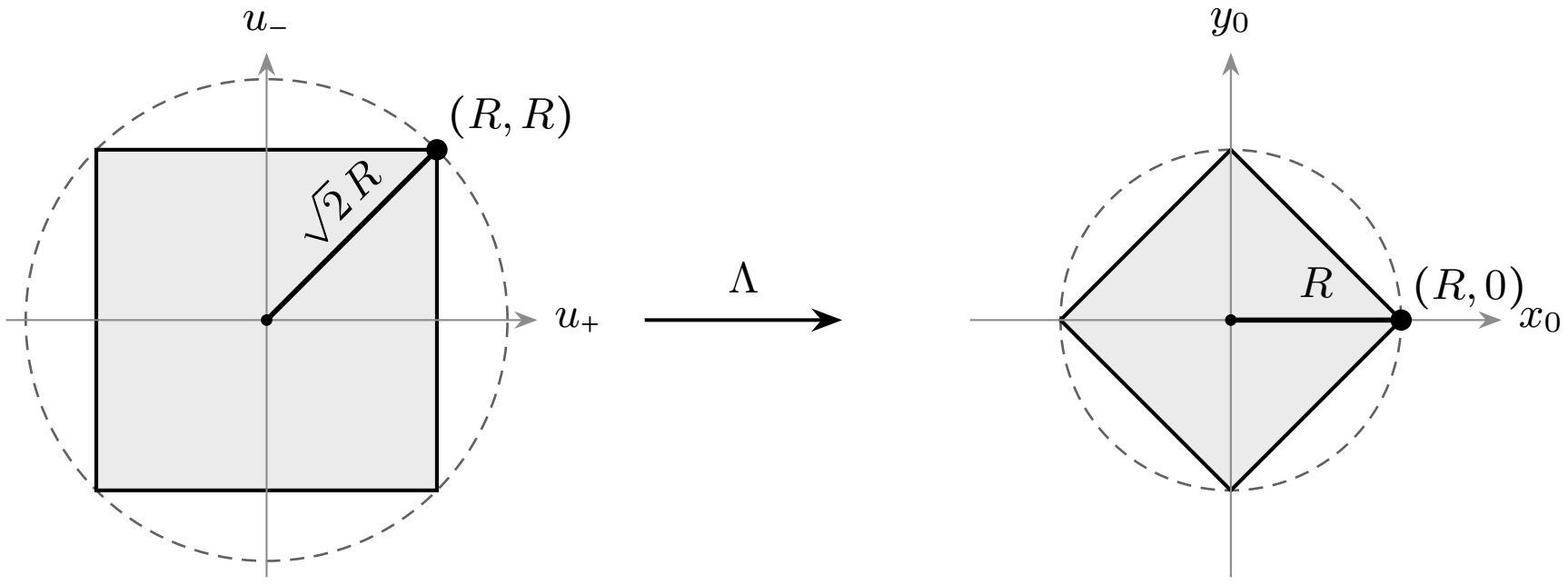

\begin{proof}
Write $H=\lsem F,G\rsem$. Projecting away the loop coordinate
in~\eqref{eq:samelson-input-support} gives
$S\subseteq\R^n\times\bigl(B_2(R)+B_1(b)\bigr)\times T$.
By Lemma~\ref{lem:product} and~\eqref{eq:substitution}, wherever
$H\ne\base$, one of $x+y,x-y$ lies in $B_2(R)+B_1(b)$ and the
other is within $\ell_1$-distance $2L$ of this set. Hence
\begin{equation}
 x\pm y=u_\pm+v_\pm,\qquad \|u_\pm\|_2\le R,\qquad
 \|v_+\|_1+\|v_-\|_1\le2b+2L.
\end{equation}
Figure~\ref{fig:dhh-support} illustrates the change of coordinates
on the Euclidean parts $u_+$ and $u_-$ when $m=1$.
For $\Lambda(u,v)=\tfrac12(u+v,u-v)$, the parallelogram law and
triangle inequality give
\begin{equation}
 \begin{aligned}
 \|\Lambda(u_+,u_-)\|_2^2
   &=\tfrac12(\|u_+\|_2^2+\|u_-\|_2^2)\le R^2,\\
 \|\Lambda(v_+,v_-)\|_1
   &\le\|v_+\|_1+\|v_-\|_1\le2b+2L.
 \end{aligned}
\end{equation}
Thus $(x,y)\in B_2(R)+B_1(2b+2L)$ wherever $H\ne\base$. Since this
sum of balls is compact, taking closures gives~\eqref{eq:samelson-output-support}.
\end{proof}

\section{Factorization through adjoints of admissible maps}\label{sec:initial}

Throughout this section, $Q$ and $X$ denote based compact polyhedra
and $P$ denotes the reduced suspension $\Sigma Q$. We fix two
arbitrary based maps
\begin{equation}\label{eq:factorization-inputs}
 \mu\colon P\wedge P\longrightarrow P,\qquad
 \beta\colon P\longrightarrow\Omega X.
\end{equation}
For powers of two $b$, define $\mu_b\colon P^{\wedge b}\to P$
by $\mu_1=1_P$ and \mbox{$\mu_{2b}=\mu\circ(\mu_b\wedge\mu_b)$}.
We choose finite triangulations of $Q$, $P$ and $X$ with the
basepoints as vertices. We use the ambient $\ell_\infty$-metrics
from fixed polyhedral embeddings in Euclidean spaces and the
maximum metric on products.

Let $C>0$ and let $i,r,s$ be integers with $0\le r,s<i$.
We show how to choose $L>0$ and construct an $(L,C)$-admissible map
\begin{equation}\label{eq:initial-map-domain}
 F\colon\R^{2^r+1}\times\R^{2^s}\times Q^{\wedge(2^r+2^s)}
 \longrightarrow X
\end{equation}
such that the following diagram commutes up to based homotopy.
\begin{equation}\label{eq:general-factorization}
 \begin{tikzcd}[column sep=large, row sep=large]
  P^{\wedge 2^i} \arrow[r,"{\mu_{2^i}}"]
    \arrow[d,"{\mu_{2^{i-1-r}}^{\wedge 2^r}\wedge
                \mu_{2^{i-1-s}}^{\wedge 2^s}}"']
    & P \arrow[d,"\beta"] \\
  P^{\wedge(2^r+2^s)} \arrow[r,"{F^\#}"'] & \Omega X
 \end{tikzcd}
\end{equation}
To interpret the bottom arrow, we use the identification
\begin{equation}\label{eq:initial-data}
 S^{2^r}\wedge S^{2^s}\wedge Q^{\wedge(2^r+2^s)}
 \cong P^{\wedge(2^r+2^s)},
\end{equation}
obtained by pairing each circle with the corresponding copy of $Q$.

In the proof of the main theorem (Section~\ref{sec:main-proof}),
we apply this construction to the mod-$3$ Moore spaces $Q=M(\Z/3,3)$
and $P=M(\Z/3,4)$, with $\mu$ from Definition~\ref{def:rho-mu}
and the three maps $\beta=\beta_{j,0}^0$ $(j=0,1,2)$ from
Notation~\ref{not:beta}.

\begin{proposition}\label{prop:initial}
There is an integer $\nu\ge1$ such that, for all $C,i,r,s$ as above,
there exists a
$\left(\frac{2^{\nu(r+2)}}{2C},C\right)$-admissible map $F$
as in~\eqref{eq:initial-map-domain} making
diagram~\eqref{eq:general-factorization} commute up to based
homotopy. Moreover, for every $(w,x,\lambda)\in\operatorname{supp}(F)$,
we have
\begin{equation}\label{eq:initial-bound}
 \|x\|_\infty\le\frac{2^{\nu(s+2)}}{2C}.
\end{equation}
\end{proposition}

\begin{proof}[Proof of Proposition~\ref{prop:initial}]
For integers $a,b\ge0$, the recursion gives
\begin{equation}\label{eq:block-identity}
 \mu_{2^{a+b}}=\mu_{2^a}\circ\mu_{2^b}^{\wedge 2^a}.
\end{equation}
Indeed, the identity holds for $a=0$, and applying $\mu$ to two
copies of the identity for $a$ gives the identity for $a+1$.
Applying~\eqref{eq:block-identity} to the two halves of the
block with $a=r$ and $a=s$, respectively, gives
\begin{equation}\label{eq:block-cut}
 \mu_{2^i}=\mu\circ(\mu_{2^r}\wedge\mu_{2^s})\circ
 \bigl(\mu_{2^{i-1-r}}^{\wedge 2^r}\wedge
       \mu_{2^{i-1-s}}^{\wedge 2^s}\bigr).
\end{equation}
Figure~\ref{fig:dhh-cuts} shows how to cut the two halves of the
multiplication tree at different heights for $i=4$, $r=1$ and $s=2$.

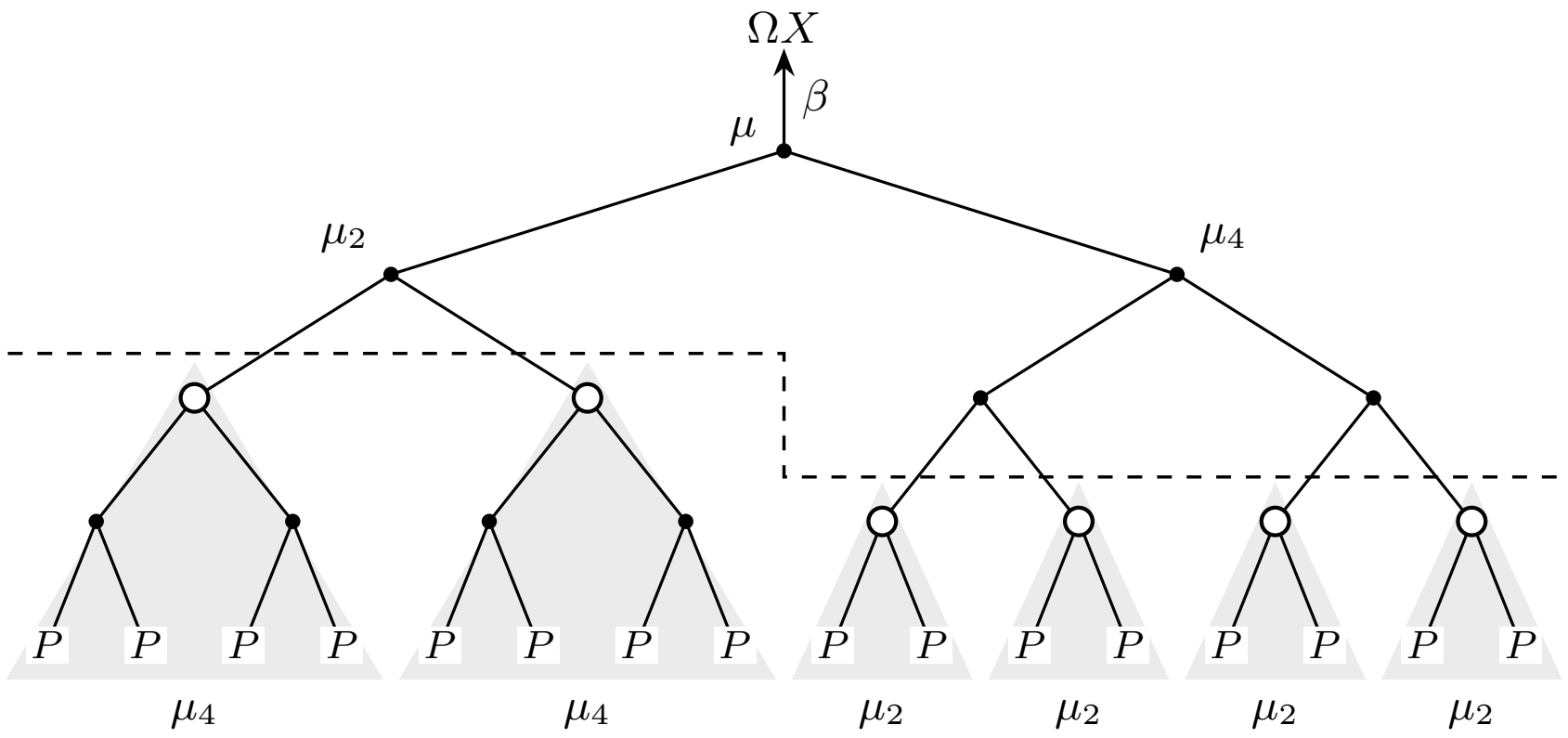
\begin{figure}[!htbp]
\centering
\begin{tikzpicture}[x=.70cm,y=.88cm,>=Stealth,font=\small,
   edge/.style={line width=.6pt,line join=round},
   chosen/.style={circle,draw,fill=white,line width=.8pt,
                   inner sep=0pt,minimum size=5.6pt}]
  \foreach \j in {0,4}{
    \fill[black!8] (\j-.42,-.28)--(\j+3.42,-.28)--
                    (\j+1.5,2.29)--cycle;
    \node at (\j+1.5,-.56) {$\mu_4$};
  }
  \foreach \j in {8,10,12,14}{
    \fill[black!8] (\j-.42,-.28)--(\j+1.42,-.28)--
                    (\j+.5,1.32)--cycle;
    \node at (\j+.5,-.56) {$\mu_2$};
  }
  \foreach \j in {0,2,...,14}
    \draw[edge] (\j,0)--(\j+.5,1)--(\j+1,0);
  \foreach \j in {0,4,8,12}
    \draw[edge] (\j+.5,1)--(\j+1.5,2)--(\j+2.5,1);
  \foreach \j in {0,8}
    \draw[edge] (\j+1.5,2)--(\j+3.5,3)--(\j+5.5,2);
  \draw[edge] (3.5,3)--(7.5,4)--(11.5,3);
  \foreach \j in {0,...,15}
    \node[inner sep=1pt,fill=white,font=\footnotesize] at (\j,0) {$P$};
  \foreach \j in {.5,2.5,...,14.5} \fill (\j,1) circle (1.55pt);
  \foreach \j in {1.5,5.5,9.5,13.5} \fill (\j,2) circle (1.55pt);
  \foreach \j in {3.5,11.5} \fill (\j,3) circle (1.55pt);
  \fill (7.5,4) circle (1.55pt);
  \draw[dashed,line width=.65pt] (-.4,2.36)--(7.5,2.36)--
                           (7.5,1.36)--(15.4,1.36);
  \foreach \j in {1.5,5.5} \node[chosen] at (\j,2) {};
  \foreach \j in {8.5,10.5,12.5,14.5} \node[chosen] at (\j,1) {};
  \node[above left=1pt] at (3.5,3) {$\mu_2$};
  \node[above right=1pt] at (11.5,3) {$\mu_4$};
  \node[left=2pt] at (7.5,4.16) {$\mu$};
  \draw[->,edge] (7.5,4)--(7.5,4.83) node[midway,right] {$\beta$};
  \node[above,inner sep=1pt] at (7.5,4.83) {$\Omega X$};
\end{tikzpicture}
\caption{The factorization of $\beta\circ\mu_{16}$ for $r=1$ and $s=2$,
read from bottom to top. Below the dashed line,
$\mu_4^{\wedge 2}\wedge\mu_2^{\wedge 4}$ produces the six copies of $P$
marked by open circles. The composite above the cut is
$\beta\circ\mu\circ(\mu_2\wedge\mu_4)\simeq F^\#$.}
\label{fig:dhh-cuts}
\end{figure}

For each power of two $b$, compose the canonical projection with $\mu_b$ to define
\begin{equation}\label{eq:mu-hat}
 \widehat\mu_b\colon [0,1]^b\times Q^b
 \longrightarrow P^{\wedge b}\xrightarrow{\ \mu_b\ }P.
\end{equation}
Explicitly, the first arrow is given by
\begin{equation}\label{eq:mu-hat-projection}
 \bigl((t_1,\ldots,t_b),(\lambda_1,\ldots,\lambda_b)\bigr)
 \longmapsto [t_1,\lambda_1]\wedge\cdots\wedge[t_b,\lambda_b],
\end{equation}
where $[t,\lambda]$ denotes the class of $(t,\lambda)$ in $P=\Sigma Q$.
Since $\mu_1=1_P$, the map $\widehat\mu_1$ is the suspension quotient
\begin{equation}\label{eq:suspension-quotient}
 \widehat\mu_1\colon[0,1]\times Q\longrightarrow P,\qquad
 (t,\lambda)\longmapsto[t,\lambda].
\end{equation}

To obtain uniform Lipschitz bounds, we use three fixed maps.
These are $\widehat\mu_1$, the composite
$\mu\colon P\times P\to P\wedge P\xrightarrow{\mu}P$,
and the evaluation map
\begin{equation}\label{eq:evaluation}
 H\colon[0,1]\times P^2\longrightarrow X,\qquad
 H(t,a,b)=\bigl(\beta(\mu(a,b))\bigr)(t).
\end{equation}
Since $\mu$ and $\beta$ are based, $H$ is constant at $\base$ on
$(\partial[0,1]\times P^2)\cup([0,1]\times(P\vee P))$.

\begin{claim}[Lipschitz representatives]\label{clm:lipschitz-representatives}
There is an integer $\nu\ge1$ such that the maps $H$ and
$\widehat\mu_{2^a}$ admit Lipschitz representatives, denoted
by the same symbols, satisfying
\begin{equation}\label{eq:representatives}
 \operatorname{Lip}(H)\le 2^\nu,\qquad
 \operatorname{Lip}(\widehat\mu_{2^a})\le 2^{\nu(a+1)}
\end{equation}
for all $a\ge0$. The homotopies are relative to the
subcomplexes collapsed by the canonical projections onto the
corresponding smash products. Each representative vanishes on a
neighborhood of the respective subcomplex.
\end{claim}

\begin{proof}[Proof of Claim~\ref{clm:lipschitz-representatives}]
Apply simplicial approximation~\cite[Theorem~2C.1]{Hat02} to the
three fixed maps $\widehat\mu_1$, $\mu$ and $H$.
For each map, subdivide until the stars of all vertices of simplices
meeting the indicated subcomplex map into the open star of the
target basepoint. Sending these vertices to the basepoint gives
the required constancy near the subcomplex and a homotopy relative
to it. Since the three representatives are piecewise linear maps
between compact polyhedra, they are Lipschitz. Choose $\nu\ge1$
so that $2^\nu$ bounds their Lipschitz constants.

For each $a\ge0$, apply the representative of $\widehat\mu_1$ to
each of the $2^a$ pairs $(t_p,\lambda_p)$ and combine the outputs
using the representative of $\mu$ in the recursion for $\mu_{2^a}$.
The resulting map is homotopic to~\eqref{eq:mu-hat} for $b=2^a$
relative to the subcomplex collapsed by the projection.
It vanishes near this subcomplex since a single basepoint input
forces the product to be the basepoint.
For the maximum metric, the $2^a$ copies of $\widehat\mu_1$ together
have Lipschitz constant at most $2^\nu$. At each of the $a$ subsequent
stages the copies of $\mu$ act on disjoint pairs, so each stage
contributes at most one further factor of $2^\nu$.
\end{proof}

Fix the representatives of Claim~\ref{clm:lipschitz-representatives}.
For $a>0$, let $\varphi_a\colon\R\to[0,1]$ be the constant extension of the
increasing affine bijection $[-a,a]\to[0,1]$. We apply $\varphi_a$
coordinatewise to vectors.
Write $w=(t,u)\in\R\times\R^{2^r}$ and represent
$\lambda\in Q^{\wedge(2^r+2^s)}$ by $(\lambda',\lambda'')\in Q^{2^r}\times Q^{2^s}$.
Put
\begin{equation}\label{eq:scales}
 L=\frac{2^{\nu(r+2)}}{2C},\qquad M=\frac{2^{\nu(s+2)}}{2C}
\end{equation}
and define
\begin{equation}\label{eq:admissible-representative}
 F(w,x,\lambda)=H\bigl(\varphi_L(t),
 \widehat\mu_{2^r}(\varphi_L(u),\lambda'),
 \widehat\mu_{2^s}(\varphi_M(x),\lambda'')\bigr).
\end{equation}
This formula descends to $Q^{\wedge(2^r+2^s)}$ since any $Q$-coordinate
equal to $\base$ forces the value $\base$.

\begin{claim}[Admissibility]\label{clm:initial-admissibility}
The map $F$ is $(L,C)$-admissible. Moreover, for every
$(w,x,\lambda)\in\operatorname{supp}(F)$, we have $\|x\|_\infty\le M$.
\end{claim}

\begin{proof}[Proof of Claim~\ref{clm:initial-admissibility}]
Each $\varphi_a$ takes values in $\{0,1\}$ outside $[-a,a]$.
Thus the vanishing near the subcomplexes in
Claim~\ref{clm:lipschitz-representatives} gives
\begin{equation}\label{eq:initial-support}
 \operatorname{supp}(F)\subseteq
 [-L,L]^{2^r+1}\times[-M,M]^{2^s}\times
 \bigl(Q^{\wedge(2^r+2^s)}\setminus\{\base\}\bigr).
\end{equation}
In particular, the support is compact and satisfies
condition~\textup{(\ref{cond:admissible-support})} of
Definition~\ref{def:admissible}.

For fixed $\lambda$, we rescale $u$ and $x$ independently
in~\eqref{eq:admissible-representative}. By~\eqref{eq:representatives}
and~\eqref{eq:scales}, the last two inputs of $H$ have respective
Lipschitz bounds
\begin{equation}\label{eq:initial-bounds}
 \frac{2^{\nu(r+1)}}{2L}=\frac{2^{\nu(s+1)}}{2M}=\frac{C}{2^\nu}.
\end{equation}
Here we use $\|x-x'\|_\infty\le\|x-x'\|_1$.
The first input has Lipschitz constant $\frac{1}{2L}\le\frac{C}{2^\nu}$.
Since $H$ is $2^\nu$-Lipschitz for the maximum metric, the
composite is $C$-Lipschitz as required in~\eqref{eq:admissible}.
\end{proof}

It remains to show that diagram~\eqref{eq:general-factorization}
commutes up to based homotopy. On each compactified real coordinate,
the rescaling followed by the quotient $[0,1]\to S^1$ has degree one.
The relative homotopies in Claim~\ref{clm:lipschitz-representatives}
descend to the smash products. Under~\eqref{eq:initial-data}, the
adjoint of~\eqref{eq:admissible-representative} therefore satisfies
\begin{equation}\label{eq:factorization-adjoint}
 F^\#\simeq \beta\circ\mu\circ(\mu_{2^r}\wedge\mu_{2^s})
 \colon P^{\wedge(2^r+2^s)}\longrightarrow\Omega X.
\end{equation}
Precomposing with the left arrow in~\eqref{eq:general-factorization}
and using~\eqref{eq:block-cut} gives $\beta\circ\mu_{2^i}$
up to based homotopy.
\end{proof}

\section{Proof of the main theorem}\label{sec:main-proof}

\begin{theorem}\label{thm:collapse}
Let $P=M(\Z/3,4)$ be the $5$-dimensional mod-$3$ Moore space.
There is a sequence of essential maps
\begin{equation}
 \alpha_i\colon \Sigma(P^{\wedge 4^i})
 \longrightarrow S^2\vee S^2,\qquad i\ge0,
\end{equation}
such that, for every graph $G$ and every map $f\colon S^2\vee S^2\to NG$,
the composite $f\circ\alpha_i$ is nullhomotopic for all sufficiently
large $i$.
\end{theorem}

\begin{notation}\label{not:main-proof}
We realize $Q=M(\Z/3,3)$ as the mapping cone of a piecewise linear
map of degree $3$ on $S^3$ and take $P=\Sigma Q$.
To apply Theorem~\ref{thm:rounding}, we use the cubical model
\begin{equation}\label{eq:model}
 S^2\vee S^2
   =(\partial[0,1]^3\times\{0\}^3)\cup(\{0\}^3\times\partial[0,1]^3)
    \subset[0,1]^6
\end{equation}
with the origin as the basepoint and the ambient $\ell_\infty$-metric.
The corresponding cubical set is $\partial\Box^3\vee\partial\Box^3$.
For $j=0,1,2$, let $\nu_j$ be given by Proposition~\ref{prop:initial}
for $\mu$ as in~\eqref{eq:mu} and
$\beta_{j,0}^0\colon P\to\Omega(S^2\vee S^2)$. Put
\begin{equation}\label{eq:common-exponent}
 \nu=\max\{\nu_0,\nu_1,\nu_2\}.
\end{equation}
\end{notation}

By Proposition~\ref{prop:unit-factorization}, it suffices to show that
for each fixed $k\ge1$ the composite $|\eta^k|\circ\alpha_i$ is
nullhomotopic for all sufficiently large $i$. The support estimate
in Proposition~\ref{prop:bracket-support} will allow us to choose
$r$ and $s$ so that the map $F$ in the next proposition vanishes
on the half-integer lattice.

\begin{proposition}\label{prop:representative}
Let $k,i\ge1$ and $r,s$ be integers such that
\begin{equation}\label{eq:admissible-sizes}
 0\le r,s<i,\qquad i\le 2^r.
\end{equation}
Then there exist a based compact polyhedron $T$ and a continuous map
$F\colon\R^{2^{i+s}}\times T\to S^2\vee S^2$ satisfying
conditions~\textup{(\ref{cond:support})} and
\textup{(\ref{cond:variation})} of Theorem~\ref{thm:rounding}
such that $\alpha_i$ factors up to based homotopy as
\begin{equation}\label{eq:final-domain}
 \Sigma(P^{\wedge 4^i})\xrightarrow{\ \theta\ }S^{2^{i+s}}\wedge T
 \xrightarrow{\ \overline F\ }S^2\vee S^2.
\end{equation}
For every $(x,\lambda)\in\operatorname{supp}(F)$, we have
\begin{equation}\label{eq:final-estimate}
 \frac{\|x\|_1}{2^{i+s}}
 \le 2^{2\nu+1}k\left(2^{\nu s-i/2}+i\,2^{\nu r-s}\right).
\end{equation}
\end{proposition}

\begin{proof}
Put $C=\frac{1}{4k}$ and define $L,M$ by~\eqref{eq:scales} with
$\nu$ as in~\eqref{eq:common-exponent}. For $j=0,1,2$, apply
Proposition~\ref{prop:initial} to $\beta_{j,0}^0$ and denote the
resulting map by $F_j^0$. Replacing $\nu_j$ by $\nu$ can only
increase the bounds $L$ and $M$ and leaves $C$ unchanged.
Thus each $F_j^0$ is $(L,C)$-admissible, and $\|x\|_\infty\le M$
for every $(w,x,\lambda)\in\operatorname{supp}(F_j^0)$.

For $0\le h<i$, we carry out the two recursions in parallel
\begin{equation}\label{eq:parallel-brackets}
 F_j^{h+1}=\lsem F_j^h,F_{j+1}^h\rsem,
 \qquad
 \beta_{j,i}^{h+1}=[\beta_{j,i}^h,\beta_{j+1,i}^h],
\end{equation}
where $j=0,1,2$ and $j+1$ is taken modulo $3$. The first uses
Definition~\ref{def:double-bracket} and the second
is~\eqref{eq:samelson-round}.

For the domains and admissibility bounds of $F_j^h$, put
\begin{equation}\label{eq:iteration}
 \begin{gathered}
 n_h=2^r-h,\qquad m_h=2^{s+h},\qquad L_h=2^hL,\\
 T_0=Q^{\wedge(2^r+2^s)},\qquad
 T_{h+1}=\Sigma^{n_h+1}(T_h^{\wedge 2})\qquad(0\le h<i).
 \end{gathered}
\end{equation}
At step $h$ we form the double brackets with $L_h$ in place of
$L$. We may use the same metric on $T_h$ for all three pairs
by rescaling it to satisfy Construction~\ref{con:product} for
each pair. Since $i\le2^r$, we have $n_h\ge1$ for $h<i$.
Thus Proposition~\ref{prop:iteration} gives $(L_h,C)$-admissible maps
\begin{equation}\label{eq:bracket-iterates}
 F_j^h\colon\R^{n_h+1}\times\R^{m_h}\times T_h\longrightarrow S^2\vee S^2
 \qquad(0\le h\le i).
\end{equation}

Using~\eqref{eq:initial-data}, we identify the domain of $(F_j^0)^\#$
with $P^{\wedge(2^r+2^s)}$. By~\eqref{eq:bracket-identification},
each step replaces the domain by its smash square. Thus after $h$
steps we obtain
\begin{equation}\label{eq:iterated-domains}
 \Sigma^{n_h+m_h}T_h\cong
 \bigl(P^{\wedge(2^r+2^s)}\bigr)^{\wedge 2^h}
 \qquad(0\le h\le i).
\end{equation}
Under this identification, we claim that the diagram
\begin{equation}\label{eq:map-beta}
 \begin{tikzcd}[column sep=huge, row sep=large]
  P^{\wedge 2^{i+h}} \arrow[rr,"{\beta_{j,i}^h}"]
    \arrow[dr,"{\bigl(\mu_{2^{i-1-r}}^{\wedge 2^r}\wedge
                       \mu_{2^{i-1-s}}^{\wedge 2^s}\bigr)^{\wedge 2^h}}"']
    & & \Omega(S^2\vee S^2) \\
  & \Sigma^{n_h+m_h}T_h \arrow[ur,"{(F_j^h)^\#}"'] &
 \end{tikzcd}
\end{equation}
commutes up to based homotopy for $0\le h\le i$ and $j=0,1,2$.
For $h=0$, the triangle follows from the square~\eqref{eq:general-factorization}
with $\beta=\beta_{j,0}^0$. Indeed, the composite of its top and right arrows is
$\beta_{j,0}^0\circ\mu_{2^i}=\beta_{j,i}^0$ by~\eqref{eq:beta-ji}
and $\mu_1=1_P$. For the induction step, Proposition~\ref{prop:iteration} gives
\begin{equation}\label{eq:adjoint-step}
 (F_j^{h+1})^\#\simeq[(F_j^h)^\#,(F_{j+1}^h)^\#].
\end{equation}
Precomposing~\eqref{eq:adjoint-step} with the smash square of the left
arrow at stage $h$ gives $[\beta_{j,i}^h,\beta_{j+1,i}^h]=\beta_{j,i}^{h+1}$
by naturality and the induction hypothesis.

At the last step, $m_i=2^{i+s}$. Put $T=\Sigma^{n_i+1}T_i$.
For $w\in\R^{n_i+1}$ and $\lambda\in T_i$, define
\begin{equation}\label{eq:last-map}
 F\colon\R^{m_i}\times T\longrightarrow S^2\vee S^2,\qquad
 F(x,w\wedge\lambda)=F_0^i(w,x,\lambda)
\end{equation}
with $F(x,\base)=\base$. The support condition in
Definition~\ref{def:admissible} ensures continuity. Put
\begin{equation}\label{eq:theta}
 \theta\colon \Sigma(P^{\wedge 4^i})
 \longrightarrow S^{n_i+1}\wedge S^{m_i}\wedge T_i
 \xrightarrow{\ \cong\ } S^{m_i}\wedge T,
\end{equation}
where the first arrow is the suspension of the left arrow
in~\eqref{eq:map-beta} for $h=i$ and the second interchanges
the two sphere factors.
Taking adjoints in~\eqref{eq:map-beta} for $h=i$ and $j=0$ gives
$\overline F\circ\theta\simeq\alpha_i$ by Lemma~\ref{lem:alpha-samelson}.
The $(L_i,C)$-admissibility of $F_0^i$ gives~(\ref{cond:support})
and bounds the variation in~(\ref{cond:variation}) by
$C<\frac{1}{3k}$.

By~\eqref{eq:initial-bound} and the inclusion
$[-M,M]^{2^s}\subseteq B_2(2^{s/2}M)$, we have
\begin{equation}\label{eq:initial-support-ball}
 \operatorname{supp}(F_j^0)\subseteq
 \R^{n_0+1}\times B_2(2^{s/2}M)\times T_0.
\end{equation}
Applying Proposition~\ref{prop:bracket-support}
at each step of~\eqref{eq:parallel-brackets} gives, for $0\le h\le i$
and $j=0,1,2$,
\begin{equation}\label{eq:iterated-support}
 \operatorname{supp}(F_j^h)\subseteq
 \R^{n_h+1}\times\bigl(B_2(2^{s/2}M)+B_1(b_h)\bigr)\times T_h,
\end{equation}
where
\begin{equation}\label{eq:support-recursion}
 b_0=0,\qquad b_{h+1}=2b_h+2L_h,\qquad b_h=hL_h.
\end{equation}
Divide the recurrence by $L_{h+1}=2L_h$ to obtain the last identity.
By~\eqref{eq:last-map} and~\eqref{eq:iterated-support}, every
$(x,\lambda)\in\operatorname{supp}(F)$ satisfies
$x\in B_2(2^{s/2}M)+B_1(b_i)$, since this sum is closed.
By Cauchy--Schwarz and~\eqref{eq:scales} with $C=\frac{1}{4k}$,
\begin{equation}
 \frac{\|x\|_1}{m_i}
 \le \frac{\sqrt{m_i}\,2^{s/2}M+b_i}{m_i}
 =\frac{M}{2^{i/2}}+\frac{iL}{2^s}
 =2^{2\nu+1}k\left(2^{\nu s-i/2}+i\,2^{\nu r-s}\right).
 \qedhere
\end{equation}
\end{proof}

\begin{proof}[Proof of Theorem~\ref{thm:collapse}]
The maps $\alpha_i$ of Construction~\ref{con:direct} are essential
by Proposition~\ref{prop:essential}. Fix a graph $G$ and a map
$f\colon S^2\vee S^2\to NG$. Applying Proposition~\ref{prop:unit-factorization}
to the finite cubical set $\partial\Box^3\vee\partial\Box^3$
and using~\eqref{eq:general-unit}, we obtain an integer $k\ge1$
and a factorization of $f$ up to homotopy
\begin{equation}\label{eq:unit-main}
 S^2\vee S^2\xrightarrow{\ |\eta^k|\ }
 |N_kG_k(S^2\vee S^2)|\xrightarrow{\ u\ }NG.
\end{equation}
Here $[u]=[|i_1|]^{-1}\circ[|i_k|]\circ[|N_k(g_k)|]$ in the
homotopy category of spaces, where $g_k$ is the graph map of
Proposition~\ref{prop:unit-factorization}.

Fix this $k$. For each $i\ge1$, put $r=\lceil\log_2 i\rceil$
and $s=(\nu+2)r$. Then $i\le 2^r<2i$, and $s<i$ for all
sufficiently large $i$ since $s$ grows at most logarithmically.
Thus~\eqref{eq:admissible-sizes} holds for all such $i$, and we
can apply Proposition~\ref{prop:representative}.

The two terms in~\eqref{eq:final-estimate} satisfy
\begin{equation}\label{eq:limits}
 2^{\nu s-i/2}
 \le\frac{(2i)^{\nu(\nu+2)}}{2^{i/2}}\longrightarrow0,
 \qquad
 i\,2^{\nu r-s}=\frac{i}{2^{2r}}\le\frac1i\longrightarrow0.
\end{equation}
Hence for all sufficiently large $i$, if $F(x,\lambda)\ne\base$,
then $\|x\|_1<2^{i+s-1}$. Every $x\in(\Z+\tfrac12)^{2^{i+s}}$
satisfies $\|x\|_1\ge 2^{i+s-1}$, since each coordinate has
absolute value at least $\tfrac12$. Thus $F$ vanishes on
$(\Z+\tfrac12)^{2^{i+s}}\times T$, giving
condition~(\ref{cond:lattice}) of Theorem~\ref{thm:rounding}.
Figure~\ref{fig:dhh-lattice} illustrates this separation from the
half-integer lattice in dimension two. In~\eqref{eq:iterated-support}
at $h=i$, the corresponding parameters are $N=m_i=2^{i+s}$,
$R=2^{s/2}M$ and $b=b_i$.

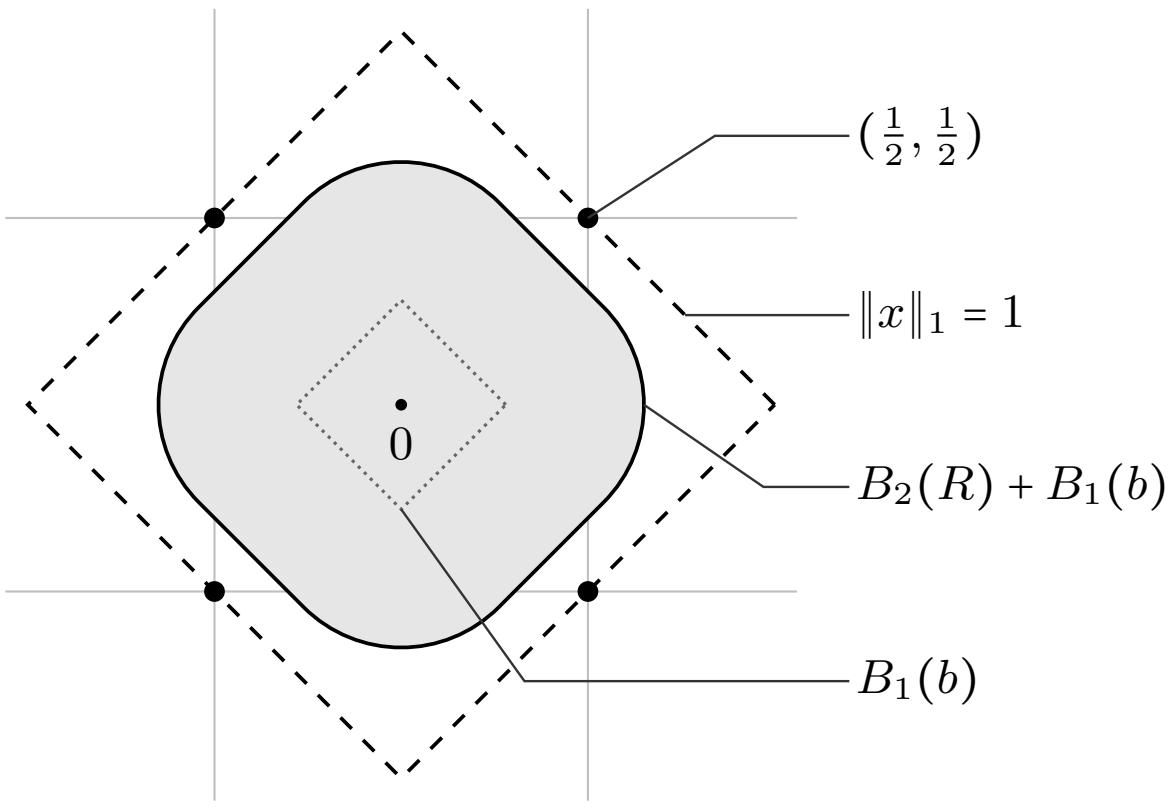
\begin{figure}[!htbp]
\centering
\begin{tikzpicture}[x=2.47cm,y=2.47cm,font=\small,>=Stealth,
   lab/.style={anchor=west,inner sep=1pt},
   callout/.style={line width=.45pt,draw=black!80}]
  \def\latticeoffset{.28}
  \def\latticeradius{.37}
  \pgfmathsetmacro{\latticediag}{\latticeradius/sqrt(2)}
  \draw[black!25] (-1.06,-.5)--(1.06,-.5) (-1.06,.5)--(1.06,.5)
                  (-.5,-1.06)--(-.5,1.06) (.5,-1.06)--(.5,1.06);
  \draw[dashed,line width=.7pt] (1,0)--(0,1)--(-1,0)--(0,-1)--cycle;
  \draw[fill=black!10,line width=.7pt]
    (\latticeoffset+\latticediag,-\latticediag) arc[start angle=-45,end angle=45,radius=\latticeradius]
    --(\latticediag,\latticeoffset+\latticediag) arc[start angle=45,end angle=135,radius=\latticeradius]
    --(-\latticeoffset-\latticediag,\latticediag) arc[start angle=135,end angle=225,radius=\latticeradius]
    --(-\latticediag,-\latticeoffset-\latticediag) arc[start angle=225,end angle=315,radius=\latticeradius]--cycle;
  \draw[black!60,densely dotted,line width=.6pt]
    (\latticeoffset,0)--(0,\latticeoffset)--(-\latticeoffset,0)--(0,-\latticeoffset)--cycle;
  \fill (0,0) circle (1.1pt) node[below=1pt] {$0$};
  \foreach \i in {-.5,.5} \foreach \j in {-.5,.5}
    \fill (\i,\j) circle (1.95pt);
  \draw[callout] (.5,.5)--(.84,.72)--(1.20,.72)
      node[lab] {$(\tfrac12,\tfrac12)$};
  \draw[callout] (.76,.24)--(1.20,.24)
      node[lab] {$\|x\|_1=1$};
  \draw[callout] (.65,0)--(.97,-.22)--(1.20,-.22)
      node[lab] {$B_2(R)+B_1(b)$};
  \draw[callout] (0,-\latticeoffset)--(.33,-.74)--(1.20,-.74)
      node[lab] {$B_1(b)$};
\end{tikzpicture}
\caption{The lattice condition for $N=2$. The four points of
$(\mathbb Z+\tfrac12)^2$ nearest the origin lie on the dashed boundary.
When $\sqrt{2}\,R+b<1$, the shaded set lies strictly
inside it. In dimension $N$ the corresponding sufficient condition
is $\sqrt N\,R+b<N/2$.}
\label{fig:dhh-lattice}
\end{figure}

All three conditions now hold. By Theorem~\ref{thm:rounding}
and Remark~\ref{rem:cubical-parameters}, the composite
$|\eta^k|\circ\overline F$ is based nullhomotopic.
Using the factorizations~\eqref{eq:final-domain}
and~\eqref{eq:unit-main}, we obtain
\begin{equation}
 f\circ\alpha_i\simeq
 u\circ|\eta^k|\circ\overline F\circ\theta\simeq\base .
 \qedhere
\end{equation}
\end{proof}

\begin{corollary}\label{cor:wedge}
The wedge $S^2\vee S^2$ is not a homotopy retract of the cubical
nerve of any graph. In particular, the cubical nerve functor
$N\colon\Gra_\infty\to\mathsf{Spc}$ is not essentially surjective.
\end{corollary}

\begin{proof}
Suppose that $f\colon S^2\vee S^2\to NG$ admits a homotopy left
inverse $r\colon NG\to S^2\vee S^2$. For the sequence of
Theorem~\ref{thm:collapse} and all sufficiently large $i$, we have
\begin{equation}
 \alpha_i\simeq r\circ f\circ\alpha_i\simeq\base,
\end{equation}
contradicting the essentiality of $\alpha_i$.
\end{proof}

\section{Applications}\label{sec:applications}

In this section we apply our main theorem to disprove the conjectures
and answer the questions listed in Table~\ref{tab:applications}.

\begin{table}[!htbp]
\caption{Conjectures and questions addressed in Section~\ref{sec:applications}.}
\label{tab:applications}
\centering
\small
\setlength{\tabcolsep}{2pt}
\renewcommand{\arraystretch}{1.24}
\begin{tabular*}{\linewidth}{@{\extracolsep{\fill}}llll@{}}
\hline
\textbf{Problem} & \textbf{Authors} & \textbf{Original formulation} & \textbf{Our result} \\
\hline
Suspension & Ebel--Kapulkin--Kershaw
  & \cite[\href{https://arxiv.org/pdf/2608.04262\#page=13}{Conj.~4.3}]{EKK26}
  & Corollary~\ref{cor:suspension} \\
Stabilization & Carranza--Kapulkin
  & \cite[\href{http://aimpl.org/combhomotop/2/}{after Conj.~2.1}]{AIM23}
  & Corollary~\ref{cor:stabilization} \\
Homotopy colimits & Carranza--Kapulkin
  & \cite[\href{http://aimpl.org/combhomotop/2/}{Conj.~2.1}]{AIM23}
  & Proposition~\ref{prop:no-pushout} \\
Injective cubes & Jamil
  & \cite[\href{http://aimpl.org/combhomotop/2/}{Problem~2.3}]{AIM23}
  & Proposition~\ref{prop:injective} \\
Excision & Mili\'cevi\'c
  & \cite[\href{http://aimpl.org/combhomotop/4/}{Problem~4.2}]{AIM23}
  & Corollary~\ref{cor:closure-excision} \\
Digital homology & Staecker
  & \cite[\href{https://polipapers.upv.es/index.php/AGT/article/download/13154/14401/70638\#page=20}{Conj.~6.3}]{Sta21}
  & Proposition~\ref{prop:digital} \\
  & Jamil--Staecker--Ali
  & \cite[\href{https://arxiv.org/pdf/2205.07457v3\#page=23}{Conj.~6.9}]{JSA22}
  & Proposition~\ref{prop:digital} \\
  & Jamil--Behrens
  & \cite[\href{https://arxiv.org/pdf/2605.03894v6\#page=25}{Question~6.3}]{JB26}
  & Proposition~\ref{prop:digital} \\
\hline
\end{tabular*}
\par\smallskip
\raggedright\footnotesize
The excision result concerns the inductive product $\boxdot$ and the
two-point indiscrete interval $J_1$.
\end{table}

As a preliminary step, we study the discrete cubical homology of
the length-$n$ suspensions $\Sigma_n\Theta$ of the seven-vertex
graph $\Theta$ shown in Figure~\ref{fig:theta}.

\begin{notation}\label{not:cubical-homology}
For a graph $G$, we write
\begin{equation}\label{eq:cubical-homology}
 H_q^\Box(G)=H_q(NG;\Z)
\end{equation}
for its discrete cubical homology. This agrees with the usual
combinatorial definition by~\cite[Corollary~3.18]{BGJW21}.
We use analogous notation for pairs of graphs.
\end{notation}

\begin{definition}\label{def:graph-suspension}
For a graph $G$ and $n\ge3$, the \emph{length-$n$ suspension}
$\Sigma_nG$ is obtained from $G\otimes I_n$ by collapsing
$G\otimes\{0\}$ and $G\otimes\{n\}$ to distinct vertices
$v_-$ and $v_+$, called the \emph{poles}. The second coordinate
induces a height function on $\Sigma_nG$.

For $G=\Theta$, write
\begin{equation}\label{eq:theta-cover}
 A_n=\Sigma_n\Theta-\{v_+\},\qquad
 B_n=\Sigma_n\Theta-\{v_-\}.
\end{equation}
We regard the union
\begin{equation}
 U_n=NA_n\cup NB_n\subseteq N\Sigma_n\Theta
\end{equation}
as a CW subcomplex of the realization of the cubical nerve.
\end{definition}

\begin{lemma}\label{lem:theta-nerve}
The cubical nerve of $\Theta$ is homotopy equivalent to a wedge
of two circles,
\begin{equation}
 N\Theta\simeq S^1\vee S^1.
\end{equation}
In particular, in $\mathsf{Spc}$ we have
\begin{equation}
 \base\amalg_{N\Theta}\base\simeq S^2\vee S^2.
\end{equation}
\end{lemma}

\begin{proof}
The graph $\Theta$ has seven vertices, eight edges and girth
five. Thus $\pi_1(N\Theta)$ is free of rank two~\cite{BKLW01,CK24}.
All higher homotopy groups of $N\Theta$ vanish
by~\cite[Theorem~1.1]{Lut21} and~\cite[Theorem~5.1]{CK24}.
Hence $N\Theta\simeq S^1\vee S^1$. The pushout is the unreduced
suspension of $N\Theta$, which is homotopy equivalent to
$\Sigma N\Theta\simeq S^2\vee S^2$ by collapsing the interval
over a basepoint.
\end{proof}

\begin{proposition}\label{prop:theta}
For every $n\ge3$, the space $U_n$ is homotopy equivalent to
$S^2\vee S^2$, and the inclusion $U_n\hookrightarrow N\Sigma_n\Theta$
induces an isomorphism on integral homology through degree $n$.
Moreover,
\begin{equation}\label{eq:theta-extra}
 H_q^\Box(\Sigma_n\Theta)\ne0\qquad\text{for some }q>n.
\end{equation}
\end{proposition}

\begin{proof}
Sliding the layers of $A_n$ towards $v_-$ one step at a time
contracts $A_n$. Similarly, $B_n$ contracts to $v_+$. Projection
onto $\Theta$ is a graph homotopy equivalence
$A_n\cap B_n\cong\Theta\otimes I_{n-2}\to\Theta$.
Graph homotopies induce homotopies on nerves
\cite[Lemma~2.4.1]{EIXYZ26}. Since $NA_n$ and $NB_n$ are CW
subcomplexes with intersection $N(A_n\cap B_n)$, their union
computes the homotopy pushout. Thus, by Lemma~\ref{lem:theta-nerve},
\begin{equation}\label{eq:theta-pushout}
 U_n\simeq\base\amalg_{N\Theta}\base\simeq S^2\vee S^2.
\end{equation}

Write $[x,t]$ for the image of $(x,t)$ in $\Sigma_n\Theta$.
For each $x\in V(\Theta)$, call the image of $\{x\}\otimes I_n$
the \emph{meridian} $M_x$. Put
\begin{equation}\label{eq:meridian-union}
 V_n=U_n\cup\bigcup_{x\in V(\Theta)} NM_x.
\end{equation}
Adjoin the nerves $NM_x$ to $U_n$ one at a time. Since distinct
meridians meet only at the poles, each $NM_x$ meets the preceding
subcomplex in $NM_x\cap U_n$, the union of the nerves of the
two subpaths of $M_x$ of heights $[0,n-1]$ and $[1,n]$.
These two nerves and their intersection are contractible, so
$NM_x\cap U_n$ is contractible. Since $NM_x$ is also contractible,
each attachment is a homotopy equivalence, and so is
$U_n\hookrightarrow V_n$.

We claim that $V_n$ contains the $n$-skeleton of $N\Sigma_n\Theta$.
Any cube missing a pole lies in $U_n$. Since the poles are at
distance $n$, it remains to consider an $n$-cube
$\sigma\colon I_1^{\otimes n}\to\Sigma_n\Theta$ meeting both poles.
Their preimages are opposite corners. Choose coordinates on
$I_1^{\otimes n}$ so that $\sigma(0,\ldots,0)=v_-$ and
$\sigma(1,\ldots,1)=v_+$. We show that for some $x\in V(\Theta)$
the graph map $\sigma$ factors as
\begin{equation}\label{eq:meridian-cube}
 \sigma\colon I_1^{\otimes n}\xrightarrow{\ \sum\ } I_n
 \xrightarrow{\ \iota_x\ }\Sigma_n\Theta,
\end{equation}
where the first map sums the coordinates and $\iota_x(t)=[x,t]$
is the inclusion of the meridian $M_x$.

Indeed, every vertex $a=(a_1,\ldots,a_n)$ lies on a shortest path
between the two corners. Along this path the height increases
from $0$ to $n$ in $n$ steps, so $\sigma(a)$ has height
$a_1+\cdots+a_n$. Thus adjacent intermediate vertices map to
consecutive layers and hence have images with the same
$\Theta$-coordinate. The intermediate vertices form a connected
subgraph for $n\ge3$. To see this, identify them with the nonempty
proper subsets of $\{1,\ldots,n\}$. Each can be reduced to a
singleton by removing one element at a time, and any two distinct
singletons are joined through their union. Thus a single
$x\in V(\Theta)$ gives the factorization~\eqref{eq:meridian-cube},
so $\sigma$ lies in $NM_x\subseteq V_n$.

It follows that $N\Sigma_n\Theta$ is simply connected and that
$H_j(V_n;\Z)\to H_j(N\Sigma_n\Theta;\Z)$ is an isomorphism for $j<n$
and a surjection for $j=n$. Since $H_n(V_n;\Z)=0$, it is an
isomorphism in degree $n$ as well. If all higher homology groups
vanished, the inclusion $U_n\hookrightarrow N\Sigma_n\Theta$ would be a
homology equivalence between simply connected CW complexes,
hence a homotopy equivalence. This contradicts
Corollary~\ref{cor:wedge}.
\end{proof}

\subsection{The suspension conjecture}\label{subsec:suspension}
Ebel, Kapulkin and Kershaw~\cite[Conjecture~4.3]{EKK26}
conjectured that for every graph $G$ and every $n\ge3$,
\begin{equation}\label{eq:suspension-conjecture}
 H_{j+1}^\Box(\Sigma_nG)\cong H_j^\Box(G)
 \qquad (j\ge1).
\end{equation}

\begin{corollary}\label{cor:suspension}
For $G=\Theta$ and every $n\ge3$,
\eqref{eq:suspension-conjecture} fails for some $j\ge n$.
\end{corollary}

\begin{proof}
Take $j=q-1$ in~\eqref{eq:theta-extra}. Then the left-hand
side of~\eqref{eq:suspension-conjecture} is nonzero, whereas
$H_j^\Box(\Theta)=0$.
\end{proof}

\subsection{Stabilization of graph suspensions}\label{subsec:stabilization}
The question following~\cite[Conjecture~2.1]{AIM23} asks
whether $\Sigma_{n+1}G$ and $\Sigma_nG$ are weakly equivalent
for $n\ge5$.

\begin{corollary}\label{cor:stabilization}
For infinitely many $n\ge5$, the graphs $\Sigma_n\Theta$
and $\Sigma_{n+1}\Theta$ have nonisomorphic graded integral
cubical homology groups.
\end{corollary}

\begin{proof}
By Proposition~\ref{prop:theta}, the integer
\begin{equation}
 d_n=\min\{q>2\mid H_q^\Box(\Sigma_n\Theta)\ne0\}
\end{equation}
exists and satisfies $d_n>n$. Thus the sequence $(d_n)$ cannot
be eventually constant, so $d_n\ne d_{n+1}$ for infinitely
many $n$.
\end{proof}

\subsection{Homotopy colimits of graphs}\label{subsec:colimits}
Carranza and Kapulkin~\cite[Conjecture~2.1]{AIM23} conjectured
that the category of graphs with cubical weak equivalences
admits all small homotopy colimits. The following proposition gives
a negative answer already for a span of finite graphs.

\begin{proposition}\label{prop:no-pushout}
The span $\base\leftarrow\Theta\rightarrow\base$ has no
pushout in $\Gra_\infty$.
\end{proposition}

\begin{proof}
Suppose that the following square is a pushout in $\Gra_\infty$.
\begin{equation}\label{eq:graph-pushout}
 \begin{tikzcd}[column sep=large]
 \Theta \arrow[r] \arrow[d] & \base \arrow[d]\\
 \base \arrow[r] & D
 \end{tikzcd}
\end{equation}
By Lemma~\ref{lem:theta-nerve}, fix an identification of
$\base\amalg_{N\Theta}\base$ with $S^2\vee S^2$ in $\mathsf{Spc}$.
Applying $N$ to the two canonical maps $\base\to D$ and the
specified homotopy between the composites $\Theta\to D$
gives the comparison map
\begin{equation}
 f\colon S^2\vee S^2\longrightarrow ND.
\end{equation}
We claim that for every $n\ge3$ there is a morphism
$g_n\colon D\to\Sigma_n\Theta$ in $\Gra_\infty$ making the
following square commute up to homotopy.
\begin{equation}\label{eq:theta-factor}
 \begin{tikzcd}[column sep=large]
 U_n \arrow[r,hook] \arrow[d,"\simeq"']
   & N\Sigma_n\Theta\\
 S^2\vee S^2 \arrow[r,"f"'] & ND \arrow[u,"Ng_n"']
 \end{tikzcd}
\end{equation}
In the following map of spans in $\Gra$, the middle vertical map is the projection.
\begin{equation}
 \begin{tikzcd}[column sep=large]
 A_n \arrow[d] &
 A_n\cap B_n \arrow[l,hook'] \arrow[r,hook] \arrow[d] &
 B_n \arrow[d]\\
 \base & \Theta \arrow[l] \arrow[r] & \base
 \end{tikzcd}
\end{equation}
All three vertical maps are cubical weak equivalences. Thus the
composites $A_n\to\base\to D$ and $B_n\to\base\to D$, together
with the homotopy on $A_n\cap B_n$ induced by~\eqref{eq:graph-pushout},
exhibit $D$ as the pushout of the upper span in $\Gra_\infty$.
Since the inclusions of $A_n$ and $B_n$ into $\Sigma_n\Theta$
agree on $A_n\cap B_n$, they induce a morphism
$g_n\colon D\to\Sigma_n\Theta$.

Applying $N$ and taking pushouts in $\mathsf{Spc}$ gives the left
vertical equivalence in~\eqref{eq:theta-factor} by~\eqref{eq:theta-pushout}.
By construction of $g_n$, composing this equivalence with
$Ng_n\circ f$ gives the map
induced by the inclusions of $NA_n$ and $NB_n$ into $N\Sigma_n\Theta$,
so it is homotopic to the inclusion $U_n\hookrightarrow N\Sigma_n\Theta$.
This does not require $N$ to preserve the pushout.

Since $f$ is independent of $n$, we may first apply
Theorem~\ref{thm:collapse} to choose $i$ such that $f\circ\alpha_i$
is nullhomotopic. Now choose $n>\dim\Sigma(P^{\wedge 4^i})+1$
and consider the composite
\begin{equation}\label{eq:theta-essential}
 \tilde{\alpha}_i\colon \Sigma(P^{\wedge 4^i})\xrightarrow{\ \alpha_i\ }
 S^2\vee S^2\xrightarrow{\ \simeq\ } U_n,
\end{equation}
where the second arrow is a homotopy inverse of the left vertical
map in~\eqref{eq:theta-factor}. Since $\alpha_i$ is essential, so is $\tilde{\alpha}_i$.
On the other hand, for the inclusion $j\colon U_n\hookrightarrow
N\Sigma_n\Theta$, the same square gives
\begin{equation}
 j\circ \tilde{\alpha}_i\simeq Ng_n\circ f\circ\alpha_i\simeq\base.
\end{equation}

Thus $j\circ \tilde{\alpha}_i$ extends over the cone, giving the solid arrows
in the following commutative square.
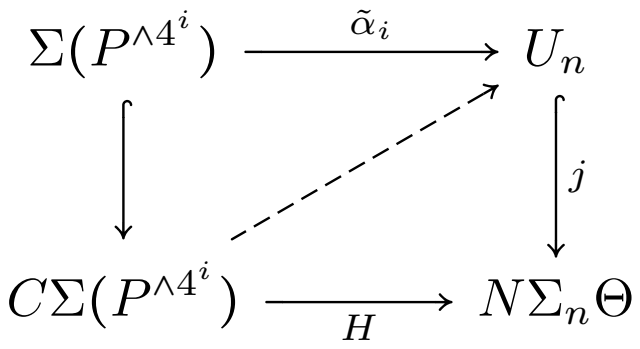
\begin{equation}\label{eq:theta-cone}
 \begin{tikzcd}[column sep=large, row sep=large]
 \Sigma(P^{\wedge 4^i}) \arrow[r,"\tilde{\alpha}_i"] \arrow[d,hook]
   & U_n \arrow[d,hook,"j"]\\
 C\Sigma(P^{\wedge 4^i}) \arrow[r,"H"'] \arrow[ur,dashed]
   & N\Sigma_n\Theta
 \end{tikzcd}
\end{equation}
Every cube of dimension less than $n$ misses at least one pole, so
\begin{equation}
 (N\Sigma_n\Theta)^{(n-1)}\subseteq U_n.
\end{equation}
Hence the pair $(N\Sigma_n\Theta,U_n)$ is $(n-1)$-connected
by~\cite[Corollary~4.12]{Hat02}. Since $\dim C\Sigma(P^{\wedge 4^i})<n$,
Hatcher's compression lemma~\cite[Lemma~4.6]{Hat02} allows us to
deform $H$ into $U_n$ while keeping it fixed on the base of the
cone. The resulting map gives the dashed arrow in~\eqref{eq:theta-cone},
making the entire diagram commute up to homotopy. This extends
$\tilde{\alpha}_i$ over the cone, contradicting its essentiality.
\end{proof}

\subsection{Cubical homology and injective cubes}\label{subsec:injective}
Jamil~\cite[Problem~2.3]{AIM23} asked whether one can compute
discrete cubical homology by restricting to injective cubes.
Jamil and Behrens~\cite[Example~5.23]{JB26} show that filling
the three squares of $K_{2,3}$ gives a $2$-sphere, although
$H_2^\Box(K_{2,3})=0$. Our examples show that restricting to
injective cubes can miss nonzero homology classes in arbitrarily
high degrees.

\begin{proposition}\label{prop:injective}
For every $n\ge3$, the graph $\Sigma_n\Theta$ admits no injective graph
map $I_1^{\otimes 3}\to \Sigma_n\Theta$, yet $H_q^\Box(\Sigma_n\Theta)\ne0$ for
some $q>n$.
\end{proposition}

\begin{proof}
If an injective $3$-cube avoids the poles, two edges at a
corner change the same factor of $\Theta\otimes I_{n-2}$.
Their other endpoints have only the corner as a common
neighbor in this product, since neither factor contains a
$4$-cycle. Thus the two edges cannot lie in an injective square.

If a corner maps to a pole, its three neighbors map to the
adjacent layer. Two distinct vertices of this layer have no
common neighbor outside it except the pole. Applying this
observation first to the three corners at distance two from
the chosen corner and then to the opposite corner puts all seven
remaining vertices in that layer. This gives a $4$-cycle in
$\Theta$, a contradiction.
The homology assertion is~\eqref{eq:theta-extra}.
\end{proof}

\begin{remark}
In $\Sigma_n\Theta$ the injective cubes generate a chain subcomplex
concentrated in degrees at most two and a cubical subset of
$N_1\Sigma_n\Theta$ of dimension at most two. Both miss the classes
in~\eqref{eq:theta-extra}.
\end{remark}

\subsection{Excision for \v{C}ech closure spaces}\label{subsec:excision}
Mili\'cevi\'c~\cite[Problem~4.2]{AIM23} asked whether cubical
homology of \v{C}ech closure spaces satisfies excision for
interior covers. Bubenik and Mili\'cevi\'c~\cite[Theorem~5.10]{BM21}
proved excision for the categorical product and raised the
question for the inductive product $\boxdot$
(see~\cite[Remark~5.8 and the discussion after Theorem~5.11]{BM21}).
For the directed interval $J_+$, Ferudun~\cite{Fer26} gave a
four-point counterexample with asymmetric closure. We consider the two-point indiscrete
interval $J_1$ and closure spaces arising from undirected graphs.

\begin{definition}\label{def:cech-closure}
A \emph{\v{C}ech closure space}~\cite[Definition~2.1]{BM21} is a set
$X$ equipped with a map $c_X\colon\mathcal P(X)\to\mathcal P(X)$
such that for all $A,B\subseteq X$,
\begin{equation}
 c_X(\emptyset)=\emptyset,\qquad A\subseteq c_X(A),\qquad
 c_X(A\cup B)=c_X(A)\cup c_X(B).
\end{equation}
We do not require $c_X$ to be idempotent.
A subset $U\subseteq X$ is a \emph{neighborhood} of $x$ if
$x\notin c_X(X\setminus U)$. A cover of $X$ is an \emph{interior cover}
if every point of $X$ has a neighborhood belonging to the cover.
A map $f\colon X\to Y$ of closure spaces is \emph{continuous} if
$f(c_X(A))\subseteq c_Y(f(A))$ for every $A\subseteq X$.

The \emph{inductive product} $X\boxdot Y$ of two \v{C}ech closure
spaces is the set $X\times Y$ with the closure operation for which
the sets
\begin{equation}\label{eq:inductive-neighborhoods}
 (U\times\{y\})\cup(\{x\}\times V)
\end{equation}
form a neighborhood base at $(x,y)$ as $U$ and $V$ range over the
neighborhoods of $x$ in $X$ and of $y$ in $Y$, respectively
\cite[Definition~2.26]{BM21}.
\end{definition}

\begin{remark}\label{rem:graph-closure}
For a graph $G$, let $\mathcal C(G)=(V(G),c_G)$ be the
\v{C}ech closure space defined by
\begin{equation}
 c_G(S)=\{x\in V(G)\mid x\leftrightarrow y
                  \text{ for some }y\in S\}.
\end{equation}
Since $c_G$ preserves arbitrary unions, it suffices to check the
continuity condition on singletons. For a map $V(G)\to V(H)$
this amounts to preserving edges. Thus $\mathcal C$ defines a
fully faithful functor from $\Gra$ to the category of \v{C}ech
closure spaces.

The smallest neighborhood of $x$ in $\mathcal C(G)$ is $c_G(\{x\})$.
Thus a cover is an interior cover if and only if each such
neighborhood is contained in a member of the cover.

The functor $\mathcal C$ takes the box product to the inductive product,
\begin{equation}\label{eq:closure-box-product}
 \mathcal C(G\otimes H)=\mathcal C(G)\boxdot\mathcal C(H).
\end{equation}
Indeed, by~\eqref{eq:inductive-neighborhoods}, the smallest
neighborhood of $(x,y)$ in $\mathcal C(G)\boxdot\mathcal C(H)$ is
\begin{equation}
 \bigl(c_G(\{x\})\times\{y\}\bigr)\cup
 \bigl(\{x\}\times c_H(\{y\})\bigr)
 =c_{G\otimes H}(\{(x,y)\}).
\end{equation}
The two terms correspond to moving along an edge of $G$ with $y$
fixed or along an edge of $H$ with $x$ fixed.

Since $\mathcal C(I_1)=J_1$, it follows from~\eqref{eq:closure-box-product}
that
\begin{equation}\label{eq:closure-cubes}
 \mathcal C(I_1^{\otimes q})=J_1^{\boxdot q}.
\end{equation}
By full faithfulness, continuous maps $J_1^{\boxdot q}\to\mathcal C(G)$
are precisely graph maps $I_1^{\otimes q}\to G$. Hence the
$(J_1,\boxdot)$-cubical homology of a graph pair is $H_*^\Box$
of that pair.
\end{remark}

\begin{proposition}\label{prop:excision}
For each $n\ge3$, the pair $\{A_n,B_n\}$ is an interior cover
of $\Sigma_n\Theta$ by contractible subgraphs. For some $q>n$, the
excision map
\begin{equation}\label{eq:theta-excision}
 H_q^\Box(B_n,A_n\cap B_n)\longrightarrow H_q^\Box(\Sigma_n\Theta,A_n)
\end{equation}
is not surjective.
\end{proposition}

\begin{proof}
No vertex is adjacent to both poles, since they are at distance
$n>2$. Thus the cover is interior. By the contractions in the
proof of Proposition~\ref{prop:theta} and the exact sequences
of the two pairs, for $q>n$ we have
\begin{equation}
 H_q^\Box(B_n,A_n\cap B_n)\cong H_{q-1}^\Box(\Theta)=0,
 \qquad H_q^\Box(\Sigma_n\Theta,A_n)\cong H_q^\Box(\Sigma_n\Theta).
\end{equation}
The latter group is nonzero for some $q>n$
by~\eqref{eq:theta-extra}.
\end{proof}

\begin{corollary}\label{cor:closure-excision}
For arbitrarily large $q$, there is a finite \v{C}ech closure
space $X$ with an interior cover $\{A,B\}$ by $(J_1,\boxdot)$-contractible
subspaces such that the inclusion $(B,A\cap B)\hookrightarrow(X,A)$
induces a nonsurjective map
\begin{equation}\label{eq:closure-excision}
 H_q^{(J_1,\boxdot)}(B,A\cap B)\longrightarrow
 H_q^{(J_1,\boxdot)}(X,A).
\end{equation}
Thus $(J_1,\boxdot)$-cubical homology does not satisfy the
excision axiom~\cite[Definition~5.18(2)]{BM21}.
\end{corollary}

\begin{proof}
For $n\ge3$, take $X=\mathcal C(\Sigma_n\Theta)$ with the subspaces
$A=\mathcal C(A_n)$ and $B=\mathcal C(B_n)$. By~\eqref{eq:closure-box-product}
and $\mathcal C(I_1)=J_1$, each step of a graph contraction gives a
one-step $(J_1,\boxdot)$-homotopy~\cite[Definition~4.6]{BM21}.
Thus $A$ and $B$ are $(J_1,\boxdot)$-contractible.
By Remark~\ref{rem:graph-closure} and Proposition~\ref{prop:excision},
they form an interior cover and~\eqref{eq:closure-excision} is
the map~\eqref{eq:theta-excision}, which is not surjective for some $q>n$.
\end{proof}

\subsection{Digital cubical singular homology}\label{subsec:digital}
Let $D\subseteq\Z^r$ be a digital image with $c_1$-adjacency,
so two distinct points are adjacent if and only if their
Euclidean distance is one. Write $G$ for its adjacency graph.
The \emph{digital cubical singular homology} of Jamil and
Ali~\cite{JA20} uses all graph maps $I_1^{\otimes q}\to G$
as singular $q$-cubes. Thus
\begin{equation}
 dH_q(D)\cong H_q^\Box(G)=H_q(NG;\Z).
\end{equation}
Staecker's \emph{$c_1$-cubical homology} $H_q^{c_1}(D)$ is
the integral homology of the elementary cubical complex formed
by the unit lattice cubes whose vertices all belong to $D$
\cite{Sta21}.

Staecker~\cite[Conjecture~6.3]{Sta21} conjectured that these
groups are isomorphic in every degree. Jamil, Staecker and
Ali~\cite[Theorem~6.8 and Conjecture~6.9]{JSA22} constructed
a comparison map
\begin{equation}
 \beta_*\colon dH_q(D)\longrightarrow H_q^{c_1}(D)
\end{equation}
and conjectured that it is an isomorphism. Jamil and
Behrens~\cite[Question~6.3]{JB26} asked more generally whether,
under a condition called quasimonophobicity, filling in the cube
subgraphs of a graph recovers its discrete cubical homology.

\begin{samepage}
\begin{proposition}\label{prop:digital}
Consider the $51$-point digital image with $c_1$-adjacency
\begin{equation}
 D=B\cup(-B)\subset\Z^3,\qquad
 B=\{0,1,2\}^3\setminus\{(1,1,1)\}.
\end{equation}
Its adjacency graph $G$ is quasimonophobic, and for some $q\ge3$,
\begin{equation}
 dH_q(D)\ne0,\qquad H_q^{c_1}(D)=0 .
\end{equation}
This disproves both conjectures and gives a negative answer to
the question of Jamil and Behrens~\cite[Question~6.3]{JB26}.
\end{proposition}
\end{samepage}

\begin{proof}
The elementary cubical complex of $D$ is
\begin{equation}
 K=\partial[0,2]^3\cup\partial[-2,0]^3\cong S^2\vee S^2 .
\end{equation}
By~\cite[Theorems~4.4 and~4.5]{JSA22}, every injective cube
in $G$ is elementary. Its image is an induced subgraph, so the
cube is rigid in the sense of~\cite[Section~5]{JB26}. Thus the complex
$\mathrm{CW}^{\Box}(G)$ obtained by filling the cubes of $G$
is $K$. The chain map $\beta$ of~\cite[Theorem~6.8]{JSA22}
sends an injective cube to its oriented elementary cube and a
noninjective cube to zero. If $\sigma$ is noninjective, then
$\beta(\partial\sigma)=0$. Thus each injective face of $\sigma$
has another face with the same image, since its coefficient
must cancel in the free abelian group on elementary cubes.
This is precisely the remaining condition for quasimonophobicity
in~\cite[Definition~5.2]{JB26}.

By~\cite[Theorem~5.22]{JB26},
\begin{equation}
 H_2(NG;\Z)\cong H_2(K;\Z)\cong\Z^2 .
\end{equation}
The space $NG$ is simply connected, since filling the elementary
squares already gives the simply connected complex $K$
\cite{BKLW01,CK24}. By the Hurewicz theorem a basis of
$H_2(NG;\Z)$ is represented by a map $S^2\vee S^2\to NG$.
If $H_q(NG;\Z)$ vanished for all $q\ge3$, the map would be an
integral homology equivalence between simply connected CW
complexes, hence a homotopy equivalence. This contradicts
Corollary~\ref{cor:wedge}. Since $K$ is two-dimensional,
$H_q^{c_1}(D)=H_q(K;\Z)$ vanishes for all $q\ge3$.
\end{proof}

\section*{Use of AI}

We developed and simplified the proofs of all the results in this
paper with the help of AI assistants. These tools also helped us
check individual arguments, locate references, draft and revise the
manuscript, and prepare the \LaTeX{} source. We have independently
verified all the proofs and take full responsibility for the
contents of this paper.

\end{document}